\documentclass[12pt]{article}
\usepackage[top=27mm,bottom=27mm,left=22mm,right=22mm]{geometry}
\usepackage[T1]{fontenc}
\usepackage{lmodern}
\usepackage{amsmath,amssymb,amsthm,mathtools}
\usepackage{aliascnt,array,booktabs,multirow,microtype,cite,needspace,etoolbox}
\usepackage[section]{algorithm}
\usepackage{algpseudocode}
\usepackage[hidelinks]{hyperref}
\usepackage[nameinlink,noabbrev,capitalise]{cleveref}

\crefformat{appendix}{#2Appendix~#1#3}
\makeatletter
\providecommand*{\theHALG@line}{}
\renewcommand*{\theHALG@line}{\theHsection.\arabic{algorithm}.\arabic{ALG@line}}
\makeatother
\newtheorem{theorem}{Theorem}[section]
\newaliascnt{lemma}{theorem}
\newtheorem{lemma}[lemma]{Lemma}
\aliascntresetthe{lemma}
\newaliascnt{proposition}{theorem}
\newtheorem{proposition}[proposition]{Proposition}
\aliascntresetthe{proposition}
\newaliascnt{corollary}{theorem}
\newtheorem{corollary}[corollary]{Corollary}
\aliascntresetthe{corollary}
\newaliascnt{conjecture}{theorem}
\newtheorem{conjecture}[conjecture]{Conjecture}
\aliascntresetthe{conjecture}
\crefname{conjecture}{Conjecture}{Conjectures}
\Crefname{conjecture}{Conjecture}{Conjectures}
\newaliascnt{question}{theorem}
\newtheorem{question}[question]{Question}
\aliascntresetthe{question}
\theoremstyle{definition}
\newaliascnt{definition}{theorem}
\newtheorem{definition}[definition]{Definition}
\aliascntresetthe{definition}
\theoremstyle{remark}
\newaliascnt{remark}{theorem}
\newtheorem{remark}[remark]{Remark}
\aliascntresetthe{remark}
\crefname{remark}{Remark}{Remarks}
\theoremstyle{definition}

\crefname{equation}{Equation}{Equations}
\Crefname{equation}{Equation}{Equations}
\crefname{algorithm}{Algorithm}{Algorithms}
\Crefname{algorithm}{Algorithm}{Algorithms}

\newcommand{\cC}{\mathcal C}
\newcommand{\cF}{\mathcal F}
\newcommand{\one}{\mathbf 1}
\newcommand{\dJ}{d_{\mathrm J}}
\DeclareMathOperator{\lcm}{lcm}
\DeclareMathOperator{\Tr}{Tr}
\DeclareMathOperator{\dist}{dist}
\hypersetup{pdftitle={A Complete Classification of Diameter-Perfect Codes in Johnson Space}, pdfsubject={Johnson spaces, Steiner systems, and prime-power localization}}

\title{{\bfseries A Complete Classification of Diameter-Perfect Codes in Johnson Space}\thanks{The work of Shitao Li was supported by the National Natural Science Foundation of China under Grants 12526612 and 126011020. The work of Minjia Shi was supported by the National Natural Science Foundation of China under Grants 12471490 and W2611002. ({\em Corresponding author: Minjia Shi})}}

\author{Xuan Wang\thanks{\raggedright School of Mathematical Sciences, Anhui University, Hefei, Anhui 230601, China. E-mail: \textsf{wang\_xuan\_ah@163.com}.},~
    Shitao Li\thanks{\raggedright School of Internet, Anhui University, Hefei, Anhui 230039, China. E-mail: \textsf{lishitao0216@163.com}.},~
    Minjia Shi\thanks{\raggedright School of Mathematical Sciences, Anhui University, Hefei, Anhui 230601, China. E-mail: \textsf{smjwcl.good@163.com}.}}
\date{}

\BeforeBeginEnvironment{theorem}{\Needspace{4\baselineskip}}
\BeforeBeginEnvironment{lemma}{\Needspace{4\baselineskip}}
\BeforeBeginEnvironment{proposition}{\Needspace{4\baselineskip}}
\BeforeBeginEnvironment{corollary}{\Needspace{4\baselineskip}}

\begin{document}

\maketitle

\begin{abstract}
    We prove Etzion's conjecture that every binary diameter-perfect constant-weight code with at least two codewords is, up to complementation, a Steiner system. This resolves a problem posed by Ahlswede, Aydinian and Khachatrian in 2001.

    In light of the complete intersection theorem and the classification of perfect codes in Johnson space by Etzion, Zhang and Zhong, the remaining challenge is to exclude the intermediate anticode case. Our key insight is that the roots of a single dual Hahn polynomial determine both the exact design strength of the code and the size of a maximum anticode. We exploit the resulting divisibility conditions to localize prime powers in a short interval and complete the proof through arithmetic arguments and exact finite computations.
\end{abstract}
\noindent\textbf{Keywords:} Diameter-perfect code, constant-weight code, Johnson space, Steiner system, code--anticode bound.

\medskip
\noindent\textbf{2020 MSC:} Primary 94B25, 05B05; Secondary 05E30, 11J86.
\section{Introduction}\label{sec:intro}

\subsection{Diameter-perfect codes in Johnson space}\label{subsec:diameter-perfect}

We identify a binary word of length \(n\) and weight \(k\) with its support, a \(k\)-subset of \([n]=\{1,\ldots,n\}\). For a finite set \(V\), write \(\binom Vr\) for the family of its \(r\)-subsets. We take \(\binom nr=0\) when \(r<0\) or \(r>n\).

\begin{definition}[Johnson space]\label{def:johnson-graph}
    The Johnson graph \(J(n,k)\) has vertex set \(\binom{[n]}k\). Two vertices are adjacent if one is obtained from the other by replacing a single point. We also write \(J(n,k)\) for the \emph{Johnson space}, the vertex set with the graph distance
    \[
        \dJ(X,Y)=k-|X\cap Y|=\tfrac12 d_{\mathrm H}(X,Y),
    \]
    where \(d_{\mathrm H}\) is the Hamming distance between the corresponding binary words.
\end{definition}

An \emph{anticode of diameter at most \(D\)} is a nonempty family \(\mathcal A\) of \(k\)-sets at pairwise Johnson distance at most \(D\). For a code \(\cC\) of minimum Johnson distance \(D+1\), Delsarte's \emph{code--anticode bound}~\cite[Theorem~3.9]{Delsarte} gives
\begin{equation}\label{eq:code-anticode}
    |\cC|\,|\mathcal A| \le \binom nk .
\end{equation}
See also \cite[Theorem~1]{AAK} and \cite[Corollary~2]{Etzion}.

\begin{definition}[Diameter-perfect code {\cite{AAK}}]\label{def:diameter-perfect}
    A code \(\cC\subseteq J(n,k)\) of minimum Johnson distance \(D+1\) is \emph{diameter-perfect} if, for a maximum anticode \(\mathcal A\) of diameter at most \(D\), equality holds in \cref{eq:code-anticode}. Here \emph{maximum} refers to cardinality among all anticodes with the prescribed diameter bound.
\end{definition}

\subsection{Perfect codes and Steiner systems}\label{subsec:perfect}

A code \(\cC\subseteq J(n,k)\) is \emph{\(e\)-perfect} if every \(k\)-set lies within distance \(e\) of exactly one codeword. For a code of minimum Johnson distance \(2e+1\), this is equivalent to equality in the sphere-packing bound~\cite[Eq.~(1.7)]{AAK}
\[
    |\cC|\sum_{r=0}^{e}\binom kr\binom{n-k}r\le\binom nk .
\]

In 1973, Delsarte~\cite[p.~55]{Delsarte} conjectured that the Johnson scheme admits only the trivial perfect codes. These are the whole space at radius zero, a single codeword whose ball covers the space, and a pair of complementary \(k\)-sets when \(n=2k\) and \(k\) is odd, in which case the radius is \((k-1)/2\).
Roos~\cite{Roos} bounded the length of a perfect constant-weight code in terms of its weight and radius. Etzion~\cite{Etzion1996} and, later, Etzion and Schwartz~\cite{EtzionSchwartz} used the incidence structure of such codes to exclude further parameter ranges. In 2026, Etzion, Zhang and Zhong~\cite{EZZfirst} reduced the conjecture to the seven radii \(1,2,4,9,10,12,16\), which Zhang and Zhong~\cite{ZZradii} then excluded. The revised paper of Etzion, Zhang and Zhong~\cite[Theorem~1.1]{EZZ} gives a complete proof of Delsarte's conjecture.

\medskip
\noindent\textbf{Steiner systems.} Steiner systems provide another natural family of diameter-perfect codes, arising from equality in the packing bound for subsets.

\begin{definition}[Designs and Steiner systems]\label{def:steiner-system}
    A family of \(k\)-subsets of an \(n\)-point set is a \emph{\(t\)-design} if the number of its members, called \emph{blocks}, containing a given \(t\)-set is independent of that set. Its \emph{exact strength} is the largest such \(t\) with \(0\le t\le k\). If every \(t\)-set lies in precisely one block, the design is a \emph{Steiner system} \(S(t,k,n)\).
\end{definition}

For a code of minimum Johnson distance \(D+1\), put \(t=k-D\). A \emph{\(t\)-star} consists of all \(k\)-sets containing a fixed \(t\)-set. With a \(t\)-star, \cref{eq:code-anticode} gives the packing bound
\[
    |\cC|\binom kt\le\binom nt .
\]
Equality holds precisely when the supports form an \(S(t,k,n)\). Every Steiner system is therefore diameter-perfect~\cite[Lemma~1]{AAK}. The complements of the blocks of a Steiner system also form a diameter-perfect code~\cite[Corollary~3]{Etzion}.

Erd\H{o}s, Ko and Rado~\cite{EKR} proved that a \(t\)-star is maximum for sufficiently large \(n\). Frankl~\cite{FranklEKR} established the sharp threshold for \(t\ge15\), and Wilson~\cite{WilsonEKR} settled the full range \(1\le t<k<n\). A \(t\)-star is maximum if and only if
\begin{equation}\label{eq:star-threshold}
    n\ge(t+1)(k-t+1).
\end{equation}
We call this the \emph{star range}. Every nontrivial Steiner system \(S(t,k,n)\) lies in this range~\cite[Corollary~4 and its proof]{AAK}.

\subsection{The classification problem}

In 2001, Ahlswede, Aydinian and Khachatrian \cite[Section~6, Problem~1]{AAK} posed the following fundamental question: Are there diameter-perfect codes in Johnson space other than those arising from Steiner systems?

Two decades later, Etzion formulated the following conjecture, making the role of complementation explicit.

\begin{conjecture}[{\cite[Conjecture~1]{Etzion}}]\label{q:classification}
    If \(\cC\subseteq J(n,k)\) is diameter-perfect and \(|\cC|\ge2\), then either the supports of \(\cC\) or their complements form a Steiner system.
\end{conjecture}

By complementation we may assume \(n\ge2k\). For \(t=k-D\), an anticode of diameter at most \(D\) is precisely a \emph{\(t\)-intersecting} family, in which any two members share at least \(t\) points.

For \(1\le D<k\), the complete intersection theorem of Ahlswede and Khachatrian~\cite{AK} guarantees a maximum anticode of the form
\[
    \cF_r(Y)=\left\{X\in\binom{[n]}k:|X\cap Y|\ge t+r\right\},\ |Y|=t+2r,\ 0\le r\le D.
\]
Choose the smallest index \(\iota\) for which \(\cF_\iota(Y)\) is maximum. Its center has size \(m=t+2\iota\le k\) by \cref{prop:optimal-index-bounds}. Write \(s=k-m=D-2\iota\).

The complete intersection theorem thus reduces the classification to three cases, represented by stars, Johnson balls, and intermediate families.

\begin{itemize}
    \item If \(m=t\), the anticode is a \(t\)-star. Equality in \cref{eq:code-anticode} holds precisely when the supports form a Steiner system \(S(t,k,n)\)~\cite[Corollary~3 and Lemma~1]{AAK}.
    \item If \(m=k\), the anticode is a Johnson ball of radius \(\iota=D/2\), so equality in \cref{eq:code-anticode} makes the code \(\iota\)-perfect. By the classification of Etzion, Zhang and Zhong~\cite{EZZfirst,ZZradii,EZZ}, the only possibility with at least two codewords is a complementary pair. Such a pair has \(t=1\), so a star is already maximum. Our choice of the smallest optimal index therefore places the pair in the star case.
\end{itemize}

Any counterexample to Etzion's conjecture must therefore lie in the \emph{intermediate range} \(t<m<k\). We prove that the code--anticode bound is strict throughout this range, settling the conjecture and completing the classification.

\Needspace{8\baselineskip}
\subsection{Main results and proof outline}\label{subsec:main-results}

\begin{theorem}[Nonexistence in the intermediate case]\label{thm:interior}
    Let \(\cC\subseteq J(n,k)\) have at least two codewords and minimum Johnson distance \(D+1\), where \(1\le D<k\) and \(n\ge2k\). If \(\iota>0\) and \(s>0\), then \(\cC\) is not diameter-perfect.
\end{theorem}

Choosing the smallest optimal index makes the three cases mutually exclusive, even when two indices attain the maximum.

\begin{center}
    \renewcommand{\arraystretch}{1.18}
    \begin{tabular}{@{}lll@{}}
        \toprule
        Parameters & Selected anticode & Classification or exclusion\\
        \midrule
        \(\iota=0\) & Star & Steiner systems (\cref{lem:star})\\
        \(\iota>0,\ s=0\) & Johnson ball & Excluded by \cite{EZZ} and minimality of \(\iota\)\\
        \(\iota>0,\ s>0\) & Intermediate family & Excluded by \cref{thm:interior}\\
        \bottomrule
    \end{tabular}
\end{center}

The following classification confirms \cref{q:classification}.

\begin{corollary}[Classification]\label{thm:main}
    Let \(\cC\subseteq J(n,k)\) have at least two codewords and minimum Johnson distance \(D+1\), where \(1\le D<k\) and \(n\ge2k\). Then \(\cC\) is diameter-perfect if and only if its supports form a Steiner system \(S(k-D,k,n)\).
\end{corollary}

By \cref{eq:star-threshold}, no such code exists for \(2k\le n<(k-D+1)(D+1)\). For \(n<2k\), the classification is \(S(n-k-D,n-k,n)\) on the complemented supports. In both cases, putting \(u=\min\{k,n-k\}\), the code size and necessary length bound are
\[
    |\cC|=\frac{\binom n{u-D}}{\binom uD},\ n\ge(D+1)(u-D+1).
\]
For \(D=0\), equality forces the whole space \(J(n,k)\), which is \(S(k,k,n)\).

The classification also answers Problem~1 of Bannai and Noda~\cite[Section~6]{BN}. Let \(d\) be the largest intersection size of two distinct blocks in a family of \(k\)-subsets of an \(n\)-set. For \(1\le i\le k-d\), the family is a \emph{\(\beta(i)\) design} if every \((d+2i-1)\)-set meets exactly one block in at least \(d+i\) points~\cite[Eq.~(1.3)]{BN}.

\begin{corollary}\label{cor:bn}
    Up to isomorphism, the only \(\beta(i)\) designs with \(d>0\) and \(1<i<k-d\) are the Witt design \(S(5,8,24)\) for \(i=2\) and its complement for \(i=3\).
\end{corollary}

\paragraph{Proof outline.}
The exact covering of smaller subsets and the two basic local Steiner systems are supplied by the work of Ahlswede, Aydinian and Khachatrian. We exploit the covering through an equitable partition of a Johnson graph on smaller subsets. The nonprincipal eigenvalues of its quotient matrix give the spectral characterization in \cref{thm:spectral}: they determine the exact design strength of the original code and yield a product formula for the maximum anticode size. Although the polynomial involved is a classical dual Hahn polynomial, it is the simultaneous use of these two consequences that drives the classification.

Our arithmetic approach develops ideas introduced by Gordon \cite{Gordon} for single-error-correcting perfect codes and extended by Etzion, Zhang and Zhong~\cite[Section~6]{EZZ} to arbitrary radii. These include squarefreeness, localization of prime powers in short intervals, and bounds on sums of reciprocal exponents. The difficulty here is to make these ideas applicable to intermediate anticodes, which are not Johnson balls. The spectral product provides large integer factors, while the exact design strength restricts their prime divisors through binomial divisibility. In the squarefree case, the resulting requirements can be compared through a sum of reciprocal prime-power exponents (\cref{prop:arithmetic-criterion}).

In \cref{sec:classification} we separate the star and ball cases and derive necessary divisibilities from local designs. In \cref{sec:tools} we establish the spectral characterization, bound the center deficit independently of the length, and exclude \(\iota=1,\ s\ge2\). We also obtain a trace identity and the prime-power localization result needed in the remaining cases. In \cref{sec:number-theory} we use the integral spectral roots when the localization interval need not be short, and otherwise compare the lower and upper bounds on the reciprocal sum. This gives \(n<12000\) for \(\iota\ge2\). In \cref{sec:remaining-cases} a finite spectral test leaves a single candidate in that range, which fails the squarefreeness condition. The remaining diameter-three case \((\iota,s)=(1,1)\) is reduced to a finite test of distances from real roots of powers of three to integers.

The appendices specify the domains, exact-arithmetic algorithms and certified outputs of the finite calculations. The accompanying verification scripts reproduce these outputs.

\section{Maximum anticodes and preliminary reductions}\label{sec:classification}

Throughout the proof we assume \(n\ge2k\), \(D\ge1\) and \(t=k-D\ge1\). We first identify the maximum anticodes that can occur in \cref{eq:code-anticode}. We then use the corresponding centers to obtain local Steiner systems.

For each integer \(0\le r\le k-t\) and each \((t+2r)\)-subset \(Y\) of \([n]\), define
\begin{equation}\label{eq:fi}
    \cF_r(Y)= \left\{X\in\binom{[n]}{k}: |X\cap Y|\ge t+r\right\}.
\end{equation}
By symmetry, \(F_r=|\cF_r(Y)|\) is independent of the choice of \(Y\). We call \(r\) an \emph{optimal index} if \(\cF_r(Y)\) is a maximum \(t\)-intersecting family.

\begin{theorem}[Complete intersection theorem {\cite{AK,AAK}}]\label{thm:ak-cit}
    Suppose \(n\ge 2k\) and \(2\le t<k\). The maximum size of a \(t\)-intersecting family is \(\max_{0\le r\le D} F_r\). Let \(0\le r\le D\).
    \par\smallskip\noindent(1) If
    \[
        (k-t+1)\left(2+\frac{t-1}{r+1}\right) < n < (k-t+1)\left(2+\frac{t-1}{r}\right),
    \]
    where the upper bound is \(+\infty\) for \(r=0\), then \(r\) is the unique optimal index.
    \par\smallskip\noindent(2) If \(r<k-t\) and
    \[
        n=(k-t+1)\left(2+\frac{t-1}{r+1}\right),
    \]
    then \(r\) and \(r+1\) are the only optimal indices.
\end{theorem}

\begin{definition}
    Let \(\iota\) denote the \emph{smallest optimal index}. We call \(Y\) the \emph{center} of \(\cF_\iota(Y)\). The size of the center is \(m=t+2\iota\), and its \emph{deficit} is \(s=k-m=D-2\iota\).
\end{definition}

Put \(K=m-1\) and \(w=t-1\), so \(K=2\iota+w\). We write \(v=n-k\) for the size of a codeword's complement, and \(h=v-k=n-2k\) for the excess length over \(2k\). For \(X\in\cF_\iota(Y)\), the number \(\nu=|Y\setminus X|\) ranges from \(0\) to \(\iota\), and \(X\) contains \(s+\nu\) of the \(v+s\) points outside \(Y\). Counting by \(\nu\) gives
\begin{equation}\label{eq:family-size}
    F_\iota=\sum_{\nu=0}^{\iota}\binom m\nu\binom{v+s}{s+\nu}.
\end{equation}
If \(s+\nu<0\) the corresponding term is zero. We next see that the choice of \(\iota\) in fact ensures \(s\ge0\).

\begin{proposition}\label{prop:optimal-index-bounds}
    Let \(\iota\) be the smallest optimal index. Then \(s\ge0\). If \(t=1\), then \(\iota=0\). If \(\iota>0\), then \(t\ge 2\) and
    \begin{equation}\label{eq:range}
        (D+1)\left(2+\frac{t-1}{\iota+1}\right) \le n < (D+1)\left(2+\frac{t-1}{\iota}\right),
    \end{equation}
    or equivalently,
    \begin{equation}\label{eq:endpoints}
        \frac{(s-1)(t-1)}{\iota+1} \le h = n-2k < \frac{(s+1)(t-1)}{\iota}.
    \end{equation}
\end{proposition}

For \(t=1\), the star is optimal by \cite{EKR}. For \(\iota>0\), \cref{eq:range} is the half-open interval in \cite[Eq.~(5.2)]{AAK}. At a tie we choose the smaller index. Subtracting \(2k\) gives \cref{eq:endpoints}, whose strict upper bound and \(h\ge0\) imply \(s\ge0\). For \(\iota=0\) we have \(s=D\).

Thus every center has size at most \(k\). The basic notation is collected here for reference.
\[
    \begin{array}{@{}cl@{}}
        \toprule
        \text{Symbol} & \text{Meaning or defining relation}\\
        \midrule
        n,k,D & \text{length, weight, minimum Johnson distance minus one}\\
        t=k-D & \text{intersection parameter of the anticode}\\
        \iota& \text{smallest optimal anticode index}\\
        m=t+2\iota& \text{center size}\\
        s=k-m=D-2\iota& \text{center deficit}\\
        v=n-k,\ h=n-2k & \text{complement size, excess length}\\
        K=m-1,\ w=t-1 & \text{shifted center size and intersection parameter}\\
        \tau=\iota+s+1 & \text{strength of }S(\tau,\iota+\tau,k)\\
        L_v=(v-\iota)/\tau & \text{replication number for the design on }v\text{ points}\\
        L_k=(k-\tau+1)/(\iota+1) & \text{replication number for the design on }k\text{ points}\\
        \bottomrule
    \end{array}
\]
The star criterion combines the sharp threshold~\cite{WilsonEKR} with the characterization of equality in \cite[Corollary~3 and Lemma~1]{AAK}.

\begin{lemma}\label{lem:star}
    The smallest optimal index is \(\iota=0\) if and only if \(n\ge(D+1)(t+1)\). In this range, diameter perfection is equivalent to the supports forming an \(S(t,k,n)\).
\end{lemma}

Below the star range, diameter perfection gives an exact covering of the \(m\)-sets.

\begin{lemma}[{\cite[Theorem~6(i)]{AAK}}]
    \label{lem:exact-cover}
    Suppose that \(\cC\) is diameter-perfect and that its smallest optimal index satisfies \(\iota>0\). Then every \(m\)-set \(Y\) has a unique codeword \(X\in\cC\) satisfying \(|Y\setminus X|\le \iota\).
\end{lemma}

\paragraph{The ball case.}\label{par:ball-case}
If \(\iota>0\) and \(s=0\), \cref{lem:exact-cover} makes any diameter-perfect code \(\iota\)-perfect. With at least two codewords, the only possibility is a complementary pair with \(n=2k\) and \(k=2\iota+1\)~\cite{EZZfirst,ZZradii,EZZ}. Then \(t=1\), contradicting \cref{prop:optimal-index-bounds}.

\paragraph{Standing assumption.}
For the proof of \cref{thm:interior}, we assume that \(\cC\) is a diameter-perfect code with at least two codewords, \(n\ge2k\), and \(\iota,s>0\), where \(\iota\) is the smallest optimal index. Unless explicitly stated otherwise, every assertion about the parameters is conditional on this assumption. We derive a contradiction by progressively restricting the admissible parameters.

The following \emph{local designs} give the first restrictions: their replication numbers and block counts constrain the two weights \(k\) and \(v=n-k\).

\begin{lemma}[Local Steiner systems {\cite[Theorem~4]{AAK}}]\label{lem:local-designs}
    The following Steiner systems exist.
    \begin{equation}\label{eq:local}
        S(D+1-\iota,D+1,k)\ \text{and}\ S(\iota+1,D+1,v).
    \end{equation}
\end{lemma}

In~\cite[Theorem~4]{AAK}, the minimum Hamming distance is denoted by \(2\delta\) and the index by \(r\), so that \(\delta=D+1\) and \(r=\iota\) in our notation. We obtain two more local designs by using centers of sizes \(m-2\) and \(m+2\). For \(\iota=1\) the first gives \(S(2,D+1,v+D)\).

\begin{lemma}\label{lem:local-design-index-one}
    \noindent(1) There exists a Steiner system \(S(2,\iota+s+2,v+s+2)\).

    \noindent(2) If \(h>(s-1)(t-1)/(\iota+1)\), then \(S(2,\iota+2,m+2)\) exists.
\end{lemma}
\begin{proof}
    For an index \(r\) with \(F_r<F_\iota\), the average of \(|\cC\cap\cF_r(Y)|\) over all \((t+2r)\)-sets \(Y\) is
    \[
        \frac{|\cC|F_r}{\binom nk}=\frac{F_r}{F_\iota}<1.
    \]
    Therefore there is a center \(Y\) for which \(|X\cap Y|\le t+r-1\) for every \(X\in\cC\).

    (1) Since \(F_{\iota-1}<F_\iota\), choose such an \((m-2)\)-set \(Y\). For each pair \(B\subseteq[n]\setminus Y\), the unique codeword \(X\) covering \(Y\cup B\) satisfies
    \[
        t+\iota\le |X\cap(Y\cup B)| \le |X\cap Y|+2\le t+\iota.
    \]
    Thus \(|X\cap Y|=t+\iota-2\) and \(B\subseteq X\setminus Y\). Conversely, each such block containing \(B\) gives a codeword covering \(Y\cup B\), so uniqueness implies that
    \[
        \{X\setminus Y:X\in\cC,\ |X\cap Y|=t+\iota-2\}
    \]
    is an \(S(2,\iota+s+2,v+s+2)\).

    (2) Under the strict lower endpoint assumption, both inequalities in \cref{eq:endpoints} are strict. By \cref{thm:ak-cit}(1), \(\iota\) is the unique optimal index, so \(F_{\iota+1}<F_\iota\). Choose an \((m+2)\)-set \(Y\) with \(|X\cap Y|\le t+\iota\) for every \(X\in\cC\). For each pair \(B\subseteq Y\), the unique codeword \(X\) covering \(Y\setminus B\) satisfies
    \[
        t+\iota\le |X\cap(Y\setminus B)|\le |X\cap Y|\le t+\iota.
    \]
    Hence \(|X\cap Y|=t+\iota\) and \(B\subseteq Y\setminus X\). As before, uniqueness shows that \(\{Y\setminus X:X\in\cC,\ |X\cap Y|=t+\iota\}\) is an \(S(2,\iota+2,m+2)\).
\end{proof}

In an \(S(t,k,n)\), the number of blocks through a fixed \(r\)-set, \(0\le r<t\), is given by~\cite[Eq.~(3.3)]{AAK}
\begin{equation}\label{eq:design-local-count}
    \frac{\binom{n-r}{t-r}}{\binom{k-r}{t-r}}\in\mathbb Z.
\end{equation}
We collect the resulting arithmetic restrictions before using them to obtain size bounds. With \(\tau=D+1-\iota=\iota+s+1\), the local replication numbers in the notation table satisfy
\[
    L_v=\frac{v-\iota}{\tau}=1+\frac{w+h}{\tau},\ L_k=\frac{k-\tau+1}{\iota+1}=1+\frac{w}{\iota+1}.
\]
Thus \(v=\iota+\tau L_v\), \(k=\tau-1+(\iota+1)L_k\), \(w=(\iota+1)(L_k-1)\), and \(h=\tau(L_v-1)-w\).

\begin{proposition}\label{cor:local-arithmetic}
    \noindent(1) The replication numbers \(L_v,L_k\) are integers. Equivalently,
    \begin{equation}\label{eq:offset}
        \iota+1\mid w,\ \tau\mid w+h.
    \end{equation}

    \noindent(2) The design divisibilities are
    \begin{equation}\label{eq:short-design-divisibility}
        \begin{aligned}
            \binom{\tau+r}{r+1}&\mid\binom{\tau L_v+r}{r+1} &&(1\le r\le \iota),\\
            \binom{\iota+1+r}{r+1}&\mid\binom{(\iota+1)L_k+r}{r+1} &&(1\le r<\tau).
        \end{aligned}
    \end{equation}

    \noindent(3) The replication numbers satisfy
    \begin{equation}\label{eq:paired}
        \iota(L_v-1)<(\iota+1)(L_k-1),\ (\tau-1)(L_k-1)\le \tau(L_v-1).
    \end{equation}

    \noindent(4) If \(\iota\ge2\), then \(\tau+1\mid2L_v\). Moreover,
    \begin{equation}\label{eq:adjacent}
        (\tau-1)(L_k-1)<\tau(L_v-1)~\Longrightarrow~\iota+2\mid2L_k.
    \end{equation}
\end{proposition}
\begin{proof}
    (1)--(2) Apply \cref{eq:design-local-count} to the two systems in \cref{lem:local-designs}. For the design on \(v\) points use sets of size \(\iota-r\), and for the design on \(k\) points use sets of size \(\tau-1-r\). Taking \(r=0\) gives \cref{eq:offset}. Positive \(r\) give \cref{eq:short-design-divisibility}.

    (3) Substituting \(w=(\iota+1)(L_k-1)\) and \(h=\tau(L_v-1)-w\) in \cref{eq:endpoints} gives \cref{eq:paired}.

    (4) Deriving \(S(\iota+1,\iota+\tau,v)\) at an \((\iota-1)\)-set yields \(S(2,\tau+1,\tau L_v+1)\). By \cref{lem:local-design-index-one}(1), the system \(S(2,\tau+1,\tau(L_v+1)+1)\) also exists. Their block counts are
    \[
        \frac{L_v(\tau L_v+1)}{\tau+1},\ \frac{(L_v+1)(\tau(L_v+1)+1)}{\tau+1}.
    \]
    Reducing their numerators modulo \(\tau+1\) gives \(L_v(1-L_v)\equiv0\) and \(L_v(L_v+1)\equiv0\). Adding them gives \(\tau+1\mid2L_v\).

    Under the strict inequality in \cref{eq:adjacent}, the lower endpoint in \cref{eq:endpoints} is strict by (3). Deriving \(S(\tau,\iota+\tau,k)\) at a \((\tau-2)\)-set and using \cref{lem:local-design-index-one}(2) gives \(S(2,\iota+2,(\iota+1)L_k+1)\) and \(S(2,\iota+2,(\iota+1)(L_k+1)+1)\). Their block counts similarly give \(\iota+2\mid L_k(1-L_k)\) and \(\iota+2\mid L_k(L_k+1)\). Adding yields \(\iota+2\mid2L_k\).
\end{proof}

\begin{proposition}\label{prop:local-design-size}
    \noindent(1) We have
    \begin{equation}\label{eq:fisher}
        v\ge \iota+\tau(\tau+1),\ k\ge(\iota+1)(\tau+1),\ \frac vk<\frac \tau\iota.
    \end{equation}
    Also,
    \begin{equation}\label{eq:weight-replication}
        w>\iota(L_v-1),\ k>\iota L_v+\tau.
    \end{equation}

    \noindent(2) If \(\iota\ge3\), then \(L_v\ge2(\tau+1)\) and
    \begin{equation}\label{eq:double}
        v\ge \iota+2\tau(\tau+1),\ k>2\iota(\tau+1)+\tau.
    \end{equation}
\end{proposition}
\begin{proof}
    (1) The bound \(k\ge(\iota+1)(\tau+1)\) is \cite[Corollary~4]{AAK}. Deriving the local system \(S(\iota+1,\iota+\tau,v)\) at an \((\iota-1)\)-set gives \(S(2,\tau+1,\tau L_v+1)\), including when \(\iota=1\). Since \(v\ge k=D+t>D+1\) for \(t\ge2\), this design is nontrivial, with \(L_v>1\). Fisher's inequality~\cite{Fisher} yields \(L_v(\tau L_v+1)/(\tau+1)\ge \tau L_v+1\), so \(L_v\ge \tau+1\). As \(v=\iota+\tau L_v\), this proves the lower bound on \(v\). Moreover, the upper endpoint in \cref{eq:endpoints} gives \(\iota h<(s+1)w<(s+1)k\), so \(\iota v=\iota k+\iota h<\tau k\). The first inequality in \cref{eq:paired} gives \(w>\iota(L_v-1)\), hence \(k=\iota+\tau+w>\iota L_v+\tau\).

    (2) Suppose \(\iota\ge3\). By (1) and \cref{cor:local-arithmetic}(4), the only possibilities below \(2(\tau+1)\) are \(L_v=\tau+1\) and \(2L_v=3(\tau+1)\). The first divisibility of \cref{eq:short-design-divisibility} for \(r=2,3\), after expanding the binomial coefficients and cancelling \(\tau\), gives in particular
    \[
        \tau+2\mid L_v(\tau L_v+1)(\tau L_v+2),\ \tau+3\mid L_v(\tau L_v+1)(\tau L_v+2)(\tau L_v+3).
    \]
    If \(L_v=\tau+1\), the first product is \(-12\) modulo \(\tau+2\). If \(2L_v=3(\tau+1)\), then \(\tau\) is odd and twice the first product is \(-60\) modulo \(\tau+2\). Since \(\tau\ge5\), the only possibilities are \((\tau,L_v)=(10,11)\) and \((13,21)\), respectively. The second product has remainder \(6\) and \(8\) modulo \(\tau+3\) in these two cases, respectively. Thus \(L_v\ge2(\tau+1)\). Substitution in \(v=\iota+\tau L_v\) and \cref{eq:weight-replication} gives \cref{eq:double}.
\end{proof}

The local designs have reduced the admissible weights to \(v=\iota+\tau L_v\) and \(k=\tau-1+(\iota+1)L_k\) subject to \cref{cor:local-arithmetic,prop:local-design-size}. These conditions will be used both in the theoretical weight estimates and in the final finite spectral test. To reduce the still unbounded parameter domain, we next exploit the partition of the \(m\)-sets at the spectral level.

\section{Spectral restrictions and parameter reductions}\label{sec:tools}
In this section we develop the spectral characterization in \cref{thm:spectral}. The spectrum yields both restrictions on the parameters and arithmetic information about the anticode size. Our immediate objective is to bound the center deficit \(s\) as follows. For \(\iota=1\) we will exclude \(s\ge2\) in \cref{thm:exclude-index-one}.

\begin{theorem}\label{prop:sign}
    If \(\iota\ge2\) and \(s>0\), then \(s\) satisfies the following bounds.
    \[
        \begin{array}{ccccc}
            \toprule
            \iota & 2 & 3 & 4, 5 & \ge6\\
            \midrule
            s & \le14 & \le10 & \le8 & \le7\\
            \bottomrule
        \end{array}
    \]
\end{theorem}

To obtain this bound and the tools for the subsequent classification, we first determine the spectral support of the indicator of the innermost distance layer. The resulting polynomial has only \(\iota\) roots, all coming from the ambient Johnson spectrum. Evaluating it at a low spectral point will give the bound on \(s\). The trace of the associated tridiagonal matrix and the smallest nonprincipal spectral index will control the remaining parameter ranges.

\subsection{Distance layers and the cap spectrum}\label{subsec:cap-incidence}

The exact covering of the \(m\)-sets allows us to work with only \(\iota+1\) distance layers instead of all vertices of \(J(n,m)\). The objective is to obtain the small quotient matrix governing these layers.

Let \(\mathsf A\) be the adjacency matrix of \(J(n,m)\). By the Johnson eigenvalue formula~\cite[Section~3]{BCIM}, its distinct eigenvalues are
\[
    \theta_j=m(n-m)-j(n+1-j),\ 0\le j\le m.
\]
They are indexed in decreasing order since \(n\ge2m\). The eigenspace for \(\theta_0\) consists of the constant vectors.

By \cref{lem:exact-cover}, each \(m\)-set \(Y\) has a unique \emph{covering codeword} \(X_Y\), characterized by \(|Y\setminus X_Y|\le \iota\), or equivalently, \(X_Y\in\cF_\iota(Y)\). For each \(X\in\cC\), the family
\[
    \left\{Y\in\binom{[n]}m:|Y\setminus X|\le \iota\right\}
\]
is called the \emph{cap} associated with \(X\). These caps partition \(\binom{[n]}m\). Define the distance of \(Y\) from its covering codeword by
\[
    r(Y)=|Y\setminus X_Y| =\min_{X\in\cC}|Y\setminus X|.
\]
Since \(0\le r(Y)\le \iota\), the distance layers
\[
    \mathcal L_r= \left\{Y\in\binom{[n]}m:r(Y)=r\right\},\ 0\le r\le \iota,
\]
form a partition of \(\binom{[n]}m\). This partition is \emph{equitable} if, for each \(r,u\), every vertex in \(\mathcal L_r\) has the same number \(B_{r,u}\) of neighbors in \(\mathcal L_u\). The matrix \(\mathsf B=(B_{r,u})\) is then called the \emph{quotient matrix}.

\begin{proposition}\label{prop:adjacency-recurrence}
    The layers \(\mathcal L_0,\ldots,\mathcal L_\iota\) form an equitable partition of \(J(n,m)\) with tridiagonal quotient matrix \(\mathsf B\). Put
    \[
        \begin{aligned}
            b_r&=\begin{cases}
                (m-r)(v-r),&0\le r<\iota,\\
                0,&r=\iota,
            \end{cases}
            &c_r&=r(s+r).
        \end{aligned}
    \]
    Then \(\mathsf B\) acts on a vector \(f=(f_0,\ldots,f_\iota)^{\mathsf T}\) by
    \begin{equation}\label{eq:rec}
        (\mathsf Bf)_r =\theta_0f_r +b_r(f_{r+1}-f_r) +c_r(f_{r-1}-f_r),
    \end{equation}
    where terms outside the index range are omitted.
\end{proposition}

\begin{proof}
    For a center \(Y\in\mathcal L_r\), let \(X\) be its covering codeword. Its four incidence regions have sizes
    \[
        |X\cap Y|=m-r,\ |Y\setminus X|=r,\ |X\setminus Y|=s+r,\ |[n]\setminus(X\cup Y)|=v-r.
    \]
    All layers are nonempty, by choosing \(Y\) with these sizes relative to a fixed codeword. A point exchange changes \(r(Y)\) by at most one. If \(r<\iota\), the same codeword covers every neighbor \(Y'\) of \(Y\). Deleting a point of \(X\cap Y\) and adding a point outside \(X\cup Y\) gives the \(b_r\) neighbors in \(\mathcal L_{r+1}\). Exchanging a point of \(Y\setminus X\) for one in \(X\setminus Y\) gives the \(c_r\) neighbors in \(\mathcal L_{r-1}\).

    If \(r=\iota\), then \(b_\iota=0\). Any neighboring center in \(\mathcal L_{\iota-1}\) has a covering codeword which also covers \(Y\), hence is \(X\). The same count gives \(c_\iota=\iota(s+\iota)\). All remaining neighbors belong to \(\mathcal L_r\). Since the degree of \(J(n,m)\) is \(\theta_0=m(n-m)\), the quotient matrix has the asserted entries.
\end{proof}

The subspace of layer-constant vectors is \(\mathsf A\)-invariant and the restriction of \(\mathsf A\) is represented by \(\mathsf B\). Let \(g=\one_{\mathcal L_0}\) be the indicator of \(\mathcal L_0\). By \cref{eq:rec}, \(\mathsf A^rg\) vanishes on layers above \(r\) and has value \(c_1\cdots c_r\) on layer \(r\), for \(0\le r\le \iota\). Thus \(g,\mathsf A g,\ldots,\mathsf A^\iota g\) form a basis of this subspace. The restriction of \(\mathsf A\) is self-adjoint. If the projection of \(g\) onto an eigenspace is nonzero, all powers \(\mathsf A^rg\) have projections proportional to it. Since these powers span the whole layer space, each eigenspace of the restriction is one-dimensional and the projection of \(g\) onto each such eigenspace is nonzero. There are therefore \(\iota+1\) distinct eigenvalues. One is \(\theta_0\) since \(g\) has positive average.

\subsection{The cap polynomial and dual Hahn polynomials}
\label{subsec:cap-evaluation}

To study the nonprincipal eigenvalues of \(\mathsf B\), we use the shifted spectral coordinate \(y=\theta+m\). For \(0\le\nu<\iota\), put
\[
    \mu_\nu=(s+\nu+1)(m-\nu-1),\ \omega_\nu=\nu(v-\nu).
\]
Let \(\mathsf J\) be the symmetric tridiagonal matrix of order \(\iota\), with rows and columns indexed by \(0,\ldots,\iota-1\), whose nonzero entries are given by
\[
    \mathsf J_{\nu,\nu}=\mu_\nu+\omega_\nu\ (0\le\nu<\iota),\ \mathsf J_{\nu-1,\nu}=\mathsf J_{\nu,\nu-1} =\sqrt{\mu_{\nu-1}\omega_\nu}\ (1\le\nu<\iota).
\]
For \(1\le\nu\le \iota\), let \(\Phi_\nu(y)\) be the characteristic polynomial of the leading principal submatrix of \(\mathsf J\) of order \(\nu\), and set \(\Phi_0(y)=1\). We call \(\Phi_\iota(y)\) the \emph{cap polynomial}.

\begin{lemma}[Spectral properties of the cap polynomial]
    \label{lem:jacobi}
    \noindent(1) The roots of \(\Phi_\iota\) are the nonprincipal eigenvalues of \(\mathsf B\) shifted by \(m\).

    \noindent(2) The polynomials \(\Phi_\nu\) satisfy \(\Phi_0(y)=1\), \(\Phi_1(y)=y-\mu_0\), and
    \begin{equation}\label{eq:cap-recurrence}
        \Phi_{\nu+1}(y) =(y-\mu_\nu-\omega_\nu)\Phi_\nu(y) -\mu_{\nu-1}\omega_\nu\Phi_{\nu-1}(y)\ (1\le\nu<\iota).
    \end{equation}

    \noindent(3) The largest root of \(\Phi_\iota\) satisfies
    \begin{equation}\label{eq:jacobi-bound}
        y_{\max} \le(\sqrt{(s+\iota)k}+\sqrt{\iota v})^2 \le\min\{4\tau k,(\sqrt{s+\iota}+\sqrt \iota)^2v\}.
    \end{equation}
\end{lemma}

\begin{proof}
    (1) The differences \(u_r=f_{r+1}-f_r\), \(0\le r<\iota\), give coordinates modulo the constant vectors. By \cref{eq:rec}, the corresponding differences of \((\mathsf B+m\mathsf I)f\) are
    \[
        c_ru_{r-1}+(\mu_r+\omega_r)u_r+b_{r+1}u_{r+1},
    \]
    with boundary terms omitted, since \(\theta_0+m-b_r-c_{r+1}=\mu_r+\omega_r\). The resulting matrix has the same diagonal as \(\mathsf J\). Since \(b_rc_r=\mu_{r-1}\omega_r\), the two characteristic polynomials satisfy the same determinant recurrence. This proves (1), as the constants form the principal eigenspace.

    (2) Expanding the characteristic determinant of the leading principal submatrix of order \(\nu+1\) along its last row gives \cref{eq:cap-recurrence}.

    (3) Let \(\mathsf L\) be the lower bidiagonal matrix with diagonal entries \(\sqrt{\mu_r}\) and subdiagonal entries \(\sqrt{\omega_r}\) at positions \((r,r-1)\). Then \(\mathsf J=\mathsf L\mathsf L^{\mathsf T}\). In particular, \(\mathsf J\) is positive definite, and
    \[
        \sqrt{y_{\max}}=\|\mathsf L\|_2\le\max_{0\le r<\iota}\sqrt{\mu_r} +\max_{0\le r<\iota}\sqrt{\omega_r}\le\sqrt{(s+\iota)k}+\sqrt{\iota v}.
    \]
    Since \(k\le v\), \(s+\iota<\tau\), and \(\iota v<\tau k\) by \cref{eq:fisher}, the second inequality in \cref{eq:jacobi-bound} follows.
\end{proof}

For \(0\le r\le\iota\), normalize the cap polynomials by
\[
    M_r=\prod_{j=0}^{r-1}\mu_j,\ \mathcal R_r(y)=\frac{(-1)^r\Phi_r(y)}{M_r},\ M_0=1.
\]
Since \(M_{r+1}=\mu_r M_r\), \cref{eq:cap-recurrence} becomes the dual Hahn recurrence with parameters \((s,v-m,m-1)\)~\cite[Eq.~(1.6.3)]{KS}. In the normalization of Koekoek and Swarttouw, we thus have \(\mathcal R_r(y)=R_r(y;s,v-m,m-1)\). Put \(z=h+2s+1\) and write the shifted Johnson eigenvalues as
\[
    y_u=\theta_{m-u}+m=u(u+z),\ 0\le u\le m.
\]

\begin{lemma}\label{lem:cap-evaluation}
    \noindent(1) The dual Hahn expansion~\cite[Eq.~(1.6.1)]{KS} is
    \begin{equation}\label{eq:T}
        \mathcal R_r(y) =\sum_{u=0}^r(-1)^u\binom ru \frac{\prod_{j=0}^{u-1}(y-y_j)}{M_u}\ (0\le r\le \iota).
    \end{equation}

    \noindent(2) We have
    \begin{equation}\label{eq:small-evals}
        \mathcal R_\iota(y_0)=1,\ \mathcal R_\iota(y_1) =1-\frac{\iota(z+1)}{(s+1)K}.
    \end{equation}
    If \(\iota\ge2\), then
    \begin{equation}\label{eq:y2-eval}
        M_2\mathcal R_\iota(y_2) ={}(s+1)(s+2)K(K-1)-2\iota(z+2)(s+2)(K-1)+\iota(\iota-1)(z+2)(z+3).
    \end{equation}
\end{lemma}

For \(y=x(x+z)\), the factors in the dual Hahn expansion take the form \((x-j)(x+z+j)=y-y_j\). At \(y=y_j\), every term with \(u>j\) vanishes. Taking \(j=0,1,2\) in \cref{eq:T} gives \cref{eq:small-evals,eq:y2-eval}.

The cap incidence matrix, indexed by \(m\)-sets \(Y\) and \(k\)-sets \(X\) with entries \(\one_{\{|Y\setminus X|\le \iota\}}\), belongs to the class of intersection matrices studied in \cite{GGM}. A related Lloyd-type criterion for equality in the clique--coclique bound was obtained in \cite[Theorem~5]{SWS}. Here the indicator of the zeroth layer is cyclic on the layer space, which lets us determine its exact spectral support.

\subsection{Spectral characterization}\label{subsec:cap-spectrum}

In their study of \(\beta(i)\) designs, Bannai and Noda~\cite[Eq.~(1.11)]{BN} announced a lower bound on the design strength in terms of the smallest positive integral zero of a binomial sum. In the intermediate case we show that this bound is exact. We also determine the full spectral support of the innermost layer and obtain a product formula for the maximum anticode size, extending the formula for Johnson balls in~\cite[Theorem~5.1]{EZZ}.

\begin{theorem}\label{thm:spectral}
    \smallskip
    \noindent(1) The roots of \(\Phi_\iota\) are \(\theta_{j_\alpha}+m\) for \(1\le\alpha\le \iota\), where \(1\le j_\iota<\cdots<j_1\le m-2\). The spectral support of \(g=\one_{\mathcal L_0}\) is precisely \(\{0,j_\iota,\ldots,j_1\}\).
    \par\smallskip
    \noindent(2) The size of the maximum anticode is
    \begin{equation}\label{eq:prod}
        F_\iota=\frac{\prod_{r=1}^{s}(v+r)}{\iota!(s+\iota)!} \prod_{\alpha=1}^{\iota}j_\alpha(n+1-j_\alpha).
    \end{equation}
    \par\smallskip
    \noindent(3) Set \(\ell=k-j_\iota+1\). The code \(\cC\) has exact design strength \(k-\ell=j_\iota-1\).

    \noindent(4) The anticode size satisfies
    \begin{equation}\label{eq:gcd}
        F_\iota\mid\gcd_{\ell\le b\le k}\binom{v+\ell}{b}.
    \end{equation}
\end{theorem}
\begin{proof}
    (1) By the layer-space argument, the eigenvalues corresponding to the spectral support of \(g\) are \(\theta_0\) and the \(\iota\) distinct nonprincipal eigenvalues of \(\mathsf B\), all of which are Johnson eigenvalues. \Cref{lem:jacobi} identifies the shifted nonprincipal eigenvalues with the roots of \(\Phi_\iota\). By \cref{eq:small-evals}, \(\mathcal R_\iota(y_0)=1\) and \(\mathcal R_\iota(y_1)>0\), since \((s+1)K-\iota(h+2s+2)=(s+1)(t-1)-\iota h>0\) by \cref{eq:endpoints}. Thus neither \(j=m\) nor \(j=m-1\) occurs.
    \par\smallskip
    (2) By (1), \(\Phi_\iota(\mathsf A+m\mathsf I)g\) is constant. Since the caps are disjoint and \(|\cC|F_\iota=\binom nk\), its average over the \(m\)-sets is
    \[
        \Phi_\iota(\theta_0+m)\frac{|\cC|\binom km}{\binom nm} =\frac{\binom{v+s}s}{F_\iota} \prod_{\alpha=1}^\iota j_\alpha(n+1-j_\alpha).
    \]
    On \(\mathcal L_\iota\), only the leading term \(\mathsf A^\iota g\) contributes, with value \(\prod_{r=1}^\iota c_r=\iota!(s+\iota)!/s!\) by \cref{eq:rec}. Equating the two values gives \cref{eq:prod}.
    \par\smallskip
    (3) Delsarte's design criterion \cite[Theorems~3.10 and~4.7]{Delsarte} (see also \cite[Proposition~5.2]{EZZ}) and part (1) show that \(\mathcal L_0\) is a \((j_\iota-1)\)-design but not a \(j_\iota\)-design. For an \(r\)-set \(S\), \(r\le m\), uniqueness of the covering codeword gives
    \[
        |\{Y\in\mathcal L_0:S\subseteq Y\}| =\binom{k-r}{m-r}|\{X\in\cC:S\subseteq X\}|.
    \]
    The positive factor is independent of \(S\). Hence the two families are simultaneously \(r\)-designs for \(r\le m\), proving the claim.
    \par\smallskip
    (4) For \(\ell\le b\le k\), prescribe \(k-b\) points to be included and \(b-\ell\) other points to be avoided. These conditions involve \(k-\ell\) points. By (3) and the design intersection formula~\cite[Proposition~1.2.1]{AssmusKey}, the number of such codewords is
    \[
        \frac{|\cC|}{\binom nk}\binom{v+\ell}{b} =\frac1{F_\iota}\binom{v+\ell}{b}.
    \]
    Its integrality gives \cref{eq:gcd}.
\end{proof}

\paragraph{Comparison with Bannai and Noda.}
By \cref{lem:exact-cover}, \(\cC\) is a \(\beta(i)\) design with \(i=\iota+1\) and \(d=t-1\). In our notation the sum \(P\) in~\cite[Eq.~(1.11)]{BN}, evaluated at \(j-1\) for \(0\le j\le m\), satisfies
\[
    \begin{aligned}
        P(j-1)&=\sum_{a=0}^\iota(-1)^a\binom ja\sum_{b=0}^{\iota-a}\binom{k-j+a}{m-j-b}\binom{v-a}{b}\\
        &=[X^{m-j}Y^\iota](1+X)^{k-j}(1+XY)^{v-j}(1-Y)^{j-1}\\
        &=\sum_{b=0}^{\iota}(-1)^{\iota-b}\binom{m-1-b}{\iota-b}\binom{k-j}{s+b}\binom{n-m-j+b}{b}\\
        &=\binom{k-j}{s}\frac{s!}{\iota!(s+\iota)!}\Phi_\iota(\theta_j+m).
    \end{aligned}
\]
In the coefficient extraction, the inner partial sum contributes \((1-Y)^{-1}\) and summation over \(a\) gives the factor \((1-Y(1+X)/(1+XY))^j\). Expanding \((1+X)^{k-j}\) with \(1+X=(1+XY)+X(1-Y)\) gives the single sum. The last equality follows from \cref{eq:T} since
\[
    \prod_{a=0}^{b-1}(\theta_j+m-y_a)=(b!)^2\binom{m-j}{b}\binom{n-m-j+b}{b}.
\]
Dividing by \(\binom{k-j}{s}\), which is positive on this range, gives a polynomial of degree \(2\iota\) in \(j\). The coefficient formula gives \(P(0)=\binom{k-1}{s+\iota}\binom{v-1}{\iota}>0\). Hence by \cref{thm:spectral}(1) the smallest positive integral zero of \(P\) is \(j_\iota-1\). Part~(3) shows that this strength is exact, while the divisibility in part~(4) needs only the lower bound.

At \(j=0\), \(P(-1)\) counts the \(m\)-sets covered by a fixed block, so \(\binom nk P(-1)=\binom nm F_\iota\). Factoring \(\Phi_\iota\) using all the indices in \cref{thm:spectral}(1) recovers \cref{eq:prod}.

We call \(j_1,\ldots,j_\iota\) the \emph{spectral indices} and \(a_\alpha=m-j_\alpha\) (\(1\le\alpha\le \iota\)) the \emph{spectral defects}. By \cref{thm:spectral}(1), we have \(2\le a_1<\cdots<a_\iota\le m-1\), and
\begin{equation}\label{eq:roots}
    y_{a_\alpha}=\theta_{j_\alpha}+m=a_\alpha(a_\alpha+z).
\end{equation}
Write \(a=a_\iota\) for the largest defect. Thus \(\ell=s+a+1\) is both the difference between the weight and the exact design strength and the width of the localization interval used below. Multiplying \cref{eq:prod} by \(\iota!(s+\iota)!/s!\) gives
\begin{equation}\label{eq:factor-normalized}
    \frac{\iota!\,(s+\iota)!}{s!}F_\iota =\binom{v+s}{s}\prod_{\alpha=1}^\iota j_\alpha(n+1-j_\alpha).
\end{equation}
Write \(C_{\iota,s}=\iota!(s+\iota)!/s!\). We use
\begin{equation}\label{eq:basic-size}
    \prod_{\alpha=1}^\iota j_\alpha\mid C_{\iota,s} F_\iota,\ C_{\iota,s}\le\left(\frac{(\iota+1)(\iota+2s+1)}4\right)^\iota \le(\tau^2/4)^\iota.
\end{equation}
The divisibility follows from \cref{eq:factor-normalized}. The arithmetic means of \(1,\ldots,\iota\) and \(s+1,\ldots,s+\iota\) are \((\iota+1)/2\) and \((\iota+2s+1)/2\), respectively. The two inequalities follow by the arithmetic--geometric mean inequality and \((\iota+1)(\iota+2s+1)=\tau^2-s^2\).

Two complementary restrictions follow from the same spectral indices. The integrality of the defects \(a_\alpha\) and the trace of \(\mathsf J\) constrain the weights even when no short localization interval is available (Range I in \cref{tab:ranges}). Moreover, \cref{eq:basic-size} supplies large factors of a multiple of \(F_\iota\), while \cref{eq:gcd} restricts the prime divisors of \(F_\iota\) via an interval whose width \(\ell=s+a+1\) is itself determined by the spectrum. The comparison of these two arithmetic restrictions is the exclusion criterion for Ranges II and III. Before applying it, we bound \(s\) by evaluating the cap polynomial at \(y_2\).

\subsection{A bound on the center deficit}\label{subsec:deficit-bounds}

The strict upper endpoint in \cref{eq:endpoints} gives a positive integer \(\beta=(s+1)w-\iota h\). Evaluating at the first admissible spectral point gives a stronger inequality for this same integer.

\begin{lemma}\label{lem:slope}
    For \(\iota\ge2\), put \(\xi=(\iota+\sqrt{\iota\tau/(s+2)})/(s+1)\). Then
    \begin{equation}\label{eq:last-sign}
        \beta(\beta-\iota-\tau)\ge \frac{\iota\tau}{s+2}(h+2s+4)(h+s+1),
    \end{equation}
    with equality exactly when \(a_1=2\). Consequently \(w>\xi h\).
\end{lemma}
\begin{proof}
    By \cref{thm:spectral}, the factorization is \(\mathcal R_\iota(y)=M_\iota^{-1}\prod_{\alpha=1}^\iota(y_{a_\alpha}-y)\). Since \(a_\alpha\ge2\) and \(y_d\) increases with \(d\), \(\mathcal R_\iota(y_2)\ge0\), with equality exactly when \(a_1=2\). Since \(\beta=(s+1)K-\iota(z+1)\) and \(\tau=\iota+s+1\), the expression for \(M_2\mathcal R_\iota(y_2)\) in \cref{eq:y2-eval}, after multiplication by \((s+1)/(s+2)\), becomes
    \begin{align*}
        &\bigl[\beta+\iota(z+1)-(s+1)\bigr]\bigl[\beta-\iota(z+3)\bigr]
        +\frac{(s+1)\iota(\iota-1)}{s+2}(z+2)(z+3)\\
        &\ =\beta(\beta-\iota-\tau)-\frac{\iota\tau}{s+2}(z+3)(z-s).
    \end{align*}
    This proves \cref{eq:last-sign}, including the equality condition. By the upper inequality in \cref{eq:endpoints}, \(\beta>0\). It follows that \(\beta>\iota+\tau\) and
    \[
        \beta^2>\beta(\beta-\iota-\tau)\ge\frac{\iota\tau}{s+2} (h+2s+4)(h+s+1)>\frac{\iota\tau}{s+2}h^2.
    \]
    Substitution of \(\beta=(s+1)w-\iota h\) yields \(w>\xi h\).
\end{proof}

The inequality in \cref{lem:slope} strengthens the upper endpoint in \cref{eq:endpoints} from \(h<\frac{s+1}{\iota}w\) to
\[
    h< \frac{s+1}{\iota+\sqrt{\iota\tau/(s+2)}}w.
\]
Combining this improved upper bound with the lower endpoint in \cref{eq:endpoints} yields a restriction on \(\iota\) and \(s\) that is independent of \(k\) and \(v\). We now use this restriction to bound \(s\).

\begin{proof}[Proof of \cref{prop:sign}]
    Since \(w>0\), \cref{lem:slope,eq:endpoints} give \(w>\xi h\ge\xi(s-1)w/(\iota+1)\). Substituting for \(\xi\) in \((s-1)\xi<\iota+1\) yields
    \[
        (s-1)\sqrt{\frac{\iota\tau}{s+2}}<2\iota+s+1.
    \]
    Squaring, using \((2\iota+s+1)^2=4\iota\tau+(s+1)^2\), and dividing by \(s+1\) yields
    \[
        (s-7)\iota(\iota+s+1)-(s+1)(s+2)<0.
    \]
    For \(\iota\ge2\) and \(s\ge8\), increasing \(\iota\) by one increases the left side by \((s-7)(2\iota+s+2)>0\). Increasing \(s\) by one increases it by \(\iota(\iota+2s-5)-2(s+2)\ge2s-10>0\). Since the values at \((2,15),(3,11),(4,9),(6,8)\) are \(16,24,2,0\), respectively, the claimed bounds follow.
\end{proof}

In particular, for \(\iota\ge2\) we have \(s\le14\) independently of \(n\) and \(k\). Moreover, for \(\iota\ge6\), it suffices to consider \(1\le s\le7\).

\subsection{The largest defect and the trace}
The preceding bound on \(s\) leaves infinitely many possible weights. We now control the largest defect and the sum of the defects in different ways. The largest defect determines the interval width \(\ell\) in the binomial divisibility of \cref{thm:spectral}(4). The sum of the defects enters the trace identity and will allow us to test integral roots without first bounding the weights.
\paragraph{The largest defect.}
By \cref{eq:roots},
\[
    y_a=(\ell-s-1)(\ell+s+h) =\ell^2-\ell-s(s+1)+ah.
\]
If \(y_a\le U^2\) and \(U\ge s(s+1)\), then \(h\ge0\) gives \(\ell^2-\ell-s(s+1)\le U^2\). Since \((U+1)^2-(U+1)-s(s+1)\ge U^2\), we obtain \(\ell\le U+1\) by monotonicity on \([1,\infty)\). Thus \cref{eq:jacobi-bound} gives the bounds
\begin{equation}\label{eq:width-general}
    \ell\le1+2\sqrt{\tau k},\ \ell\le1+\sqrt{(\iota+s)k}+\sqrt{\iota v},
\end{equation}
provided the respective quantities \(2\sqrt{\tau k}\) and \(\sqrt{(\iota+s)k}+\sqrt{\iota v}\) are at least \(s(s+1)\).

\paragraph{The trace.}
The trace is linear in the shifted weight \(K\) and the excess length \(h\). For \(s\ge2\), the sum of the defects is bounded independently of both weights. Thus fixing its integer value restricts the ratio \(K/h\) even without an upper bound on \(h\), a fact used in Range I of \cref{tab:ranges}.
\begin{lemma}\label{lem:defect-sum}
    Write \(S_1=\sum_\alpha a_\alpha\), \(S_2=\sum_\alpha a_\alpha^2\), \(C_{\rm tr}=\iota(\iota+s)\), \(\sigma_{\rm tr}=\iota(\iota-1)(2\iota-1)/3=2\sum_{r=0}^{\iota-1}r^2\), and put \(A_{\rm tr}=S_1-\binom \iota2\), \(B_{\rm tr}=(2s+1)S_1+S_2+\sigma_{\rm tr}\).

    \noindent(1) The trace identity is
    \begin{equation}\label{eq:moment-trace}
        C_{\rm tr}K=A_{\rm tr}h+B_{\rm tr}.
    \end{equation}

    \noindent(2) If \(s\ge2\), then
    \begin{equation}\label{eq:defect-sum}
        \sum_{\alpha=1}^{\iota}a_\alpha< \binom \iota2+\frac{\iota(\iota+s)(\iota+1)}{s-1}.
    \end{equation}
    In particular, \(\ell<\iota(\iota+s)(\iota+1)/(s-1)+s-\iota+2\).
\end{lemma}
\begin{proof}
    (1) By \cref{lem:jacobi,thm:spectral}, the eigenvalues of \(\mathsf J\) are \(y_{a_\alpha}\). Its diagonal entries are \(\mu_r+\omega_r\), where \(\mu_r=(s+r+1)(K-r)\), \(\omega_r=r(v-r)\), and \(v=K+s+1+h\). Expanding the diagonal entry gives \(\mu_r+\omega_r=(s+1+2r)K+rh-2r^2\). Summing over \(0\le r<\iota\) and using the eigenvalues gives
    \[
        \Tr(\mathsf J)=C_{\rm tr}K+\binom \iota2h-\sigma_{\rm tr} =\sum_{\alpha=1}^\iota a_\alpha(z+a_\alpha) =zS_1+S_2,
    \]
    which is \cref{eq:moment-trace}.

    (2) The lower endpoint \((s-1)(K-2\iota)\le(\iota+1)h\) in \cref{eq:endpoints}, together with \cref{eq:moment-trace}, yields
    \[
        \left(S_1-\binom \iota2-\frac{C_{\rm tr}(\iota+1)}{s-1}\right)h \le 2\iota C_{\rm tr}-(2s+1)S_1-S_2-\sigma_{\rm tr}.
    \]
    If \(S_1\ge\binom \iota2+C_{\rm tr}(\iota+1)/(s-1)\), the left side is nonnegative, while the right side is negative since \((2s+1)(\iota+1)>2\iota(s-1)\). This proves \cref{eq:defect-sum}. Since \(2\le a_1<\cdots<a_\iota\), we have \(\sum_{\alpha<\iota}a_\alpha\ge \iota(\iota+1)/2-1\). Subtract this bound from \cref{eq:defect-sum} and use \(\ell=s+a_\iota+1\).
\end{proof}

\subsection{Design divisibility and prime-power localization}\label{subsec:prime-localization}

Recall that \(\ell=k-j_\iota+1=s+a+1\). For a prime \(p\) and a positive integer \(N\), the valuation \(\nu_p(N)\) is the largest integer \(e\ge0\) with \(p^e\mid N\). An integer is \emph{squarefree} if no square of a prime divides it. Throughout, \(\log\) denotes the natural logarithm and \(\log_p u=\log u/\log p\).

A prime divisor of \(F_\iota\) must divide every binomial coefficient in \cref{thm:spectral}(4). This simultaneous divisibility is restrictive: a suitable power of the prime must occur as a factor of an integer just above \(v\). The following lemma makes this precise. In its squarefree case, the power itself is in \((v,v+\ell]\), rather than merely a multiple of it.

\begin{lemma}\label{lem:localized}
    If \(k\ge2\ell-1\), then for each prime \(p\mid F_\iota\) there are positive integers \(c,e\) with \(c p^e\in(v,v+\ell]\) and \(p^e>k\). Moreover, \(\nu_p(F_\iota)\le1+\lfloor\log_p((v+\ell)/k)\rfloor\). If also \(v+\ell\le2k+1\), the multiple can be taken with \(c=1\), and \(F_\iota\) is squarefree.
\end{lemma}

\begin{proof}
    Fix a prime \(p\mid F_\iota\) and take \(e=1+\lfloor\log_p k\rfloor\). Since \(k\ge2\ell-1\), \cref{eq:gcd} and the consecutive-binomial gcd formula of Joris, Oestreicher and Steinig~\cite[Theorems~1 and~2]{JOS} give
    \[
        1\le\nu_p(F_\iota)\le \sum_{j=1}^\ell\max\{0,\nu_p(v+j)-e+1\}.
    \]
    The sum is positive and \(p^e>k\ge\ell\), so exactly one multiple \(cp^e\) lies in \((v,v+\ell]\). Thus
    \[
        \nu_p(F_\iota)\le1+\nu_p(c) \le1+\left\lfloor\log_p\frac{v+\ell}{k}\right\rfloor.
    \]
    If \(v+\ell\le2k+1<2p^e\), then \(c=1\) and \(\nu_p(F_\iota)=1\).
\end{proof}
For perfect codes, the corresponding squarefree localization appears in \cite[Lemma~4.4]{EZZ}.
\subsection{Index one and the reduction to diameter three}\label{subsec:index-one}
For \(\iota=1\), the cap polynomial is linear. Its root and the optimality interval relate \(k\), \(v\), and the spectral defect. For \(s\ge2\), a local design excludes small prime divisors of \(k-D\), while localization controls those of \(j_1\). We will also use the degree-one identities at diameter three. For \(\iota=1\), we write \(j=j_1\) for the spectral index. Thus, \(j=k-s-a\) with \(a\ge2\) and \(\ell=a+s+1\).

\begin{lemma}\label{lem:index-one}
    Suppose \(\iota=1\) and \(s=D-2>0\). Then
    \begin{equation}\label{eq:index-one-data}
        \begin{aligned}
            \ell j&=av+s+1,\\
            (s+1)!\,F_1&=j(v+\ell)\prod_{r=1}^s(v+r),\\
            n&=\left(2+\frac{s+1}{a}\right)(k-s-1)+1-a .
        \end{aligned}
    \end{equation}
    If \(s>1\), then \(a<2(s+1)/(s-1)\). Moreover,
    \begin{equation}\label{eq:index-one-design}
        \gcd\bigl(k-D,(D+1)!\bigr)=1,\ D\mid v-1\ \text{and}\ D+1\mid 2(v-1),
    \end{equation}
    and \((v+\ell)/k<1+(s+1)/a\). If \(k\ge2\ell-1\) and a prime \(p>\max\{s+1,(v+\ell)/k\}\) divides \(j\), then \(\nu_p(j)=\nu_p(F_1)=1\), and there are integers \(r,e\) with \(s<r<\ell\) and \(p^e>k\) such that
    \begin{equation}\label{eq:index-one-prime}
        p\mid ar-s-1\ \text{and}\ p^e\mid v+r .
    \end{equation}
\end{lemma}

\begin{proof}
    Since \(\iota=1\), the unique root satisfies \(y_a=(s+1)(m-1)\) by \cref{lem:jacobi}(2) and the definition of \(\mu_0\). Substituting \(y_a=a(h+2s+1+a)\), \(j=m-a\), and \(h=v-k\) gives \(a(v-j)=(s+1)(j-1)\). Hence \(\ell j=av+s+1\) and
    \[
        v=j+\frac{s+1}{a}(j-1) =k-2s-a-1+\frac{s+1}{a}(k-s-1).
    \]
    The second identity of \cref{eq:index-one-data} follows from \cref{eq:prod}, since \(n+1-j=v+\ell\). The third follows by adding \(k\) to the expression for \(v\). In particular \(v+\ell=(1+(s+1)/a)(k-s-1)+1\), which gives the asserted ratio bound. For \(s>1\), \cref{eq:defect-sum} with \(\iota=1\) gives \(a<2(s+1)/(s-1)\).

    By \cref{lem:local-designs} and \cref{lem:local-design-index-one}(1), the local systems are \(S(D,D+1,k)\), \(S(2,D+1,v)\), and \(S(2,D+1,v+D)\). For any prime \(p\le D+1\), apply \cref{eq:design-local-count} to an \((D-p+1)\)-set in the first design, whose derived block size is \(p\). This gives \(p\mid\binom{k-D+p-1}{p-1}\). If \(p\mid k-D\), Lucas's theorem~\cite{Fine} gives \(\binom{k-D+p-1}{p-1}\equiv1\pmod p\), a contradiction. The replication number of the second design gives \(D\mid v-1\). Subtracting the block counts of the last two gives \(D(D+1)\mid D(2v+D-1)\), so \(D+1\mid2(v-1)\).

    Finally, for \(p\mid j\) with \(p>\max\{s+1,(v+\ell)/k\}\), the product formula gives
    \begin{equation}\label{eq:index-one-valuation}
        \nu_p(F_1)=\nu_p(j)+\nu_p(v+\ell)+ \sum_{r=1}^s\nu_p(v+r).
    \end{equation}
    By \cref{lem:localized}, \(\nu_p(F_1)\le1\) because \(p>(v+\ell)/k\). By \cref{eq:index-one-valuation}, \(1\le\nu_p(j)\le\nu_p(F_1)\le1\). The same lemma gives \(p^e\mid v+r\) for some \(1\le r\le\ell\), \(p^e>k\). If \(r\le s\) or \(r=\ell\), \cref{eq:index-one-valuation} gives a contradiction. Thus \(s<r<\ell\). Reducing \(\ell j=av+s+1\) modulo \(p\) proves \(p\mid ar-s-1\).
\end{proof}

\begin{theorem}\label{thm:exclude-index-one}
    There is no diameter-perfect code with \(\iota=1\) and \(s\ge2\).
\end{theorem}
\begin{proof}
    Assume \(s\ge2\). By \cref{lem:index-one}, we have \((a-2)(s-1)<4\). Since \(a\ge2\) and \(s\ge2\) are integers, either \(a=2\) or
    \begin{equation}\label{eq:pairs}
        (s,a)\in\{(2,3),(2,4),(2,5),(3,3),(4,3)\}.
    \end{equation}

    \par\textbf{Case \(a=2\).} Now \(j=k-D\), \(\ell=D+1\), and by \cref{eq:fisher}, \(k\ge2(D+1)\), so \(j>1\) and \(k\ge2\ell-1\). Every prime \(p\mid j\) exceeds \(D+1\) by \cref{eq:index-one-design}. Also \((v+\ell)/k<1+(s+1)/2=(D+1)/2\) by \cref{lem:index-one}. Thus \cref{eq:index-one-prime} gives \(p\mid2r-s-1\) with \(r=s+1\) or \(s+2\), so \(p\mid D-1\) or \(D+1\), impossible.

    \par\smallskip
    \textbf{Case \(a\ge3\).} We derive a contradiction by choosing a suitable factor \(x=v+r\) of the product in \cref{eq:index-one-data}. The local designs provide congruence conditions on \(x\), while prime-power localization restricts its prime divisors and their valuations.

    \par\smallskip
    (1) \emph{Choice of parameters and congruence conditions.} Since \(\ell=a+s+1\), the first identity in \cref{eq:index-one-data} gives \(\ell(j-1)=a(v-1)\). Combining this identity with \cref{eq:index-one-design}, we obtain
    \[
        \lcm\left( D,\frac{D+1}{\gcd(2,D+1)}, \frac{\ell}{\gcd(a,\ell)} \right)\mid v-1.
    \]
    For the five pairs in \cref{eq:pairs}, the least common multiples are \(20,140,40,105,168\), respectively. Choose \(r\) as in the table and put \(x=v+r\). The last column follows from (2) and (3).
    \[
        \begin{array}{cclcc}
            \toprule
            s&a&\text{Congruence}&r&\text{Divisibility}\\
            \midrule
            2&3,4,5&v\equiv1\pmod{20}&1&x\mid18\\
            3&3&v\equiv1\pmod{105}&2&x\mid288\\
            4&3&v\equiv1\pmod{168}&2&x\mid225\\
            \bottomrule
        \end{array}
    \]
    In every row \(1\le r\le s\) and \(r+1\mid x\). By \cref{lem:index-one},
    \[
        \frac{v+\ell}{k}<1+\frac{s+1}{a}\le r+1.
    \]
    The congruences and \(v>1\) give \(v-1\ge20\). Using \(k=j+\ell-1\) and \(\ell(j-1)=a(v-1)\), we obtain
    \[
        k=\ell+\frac{a(v-1)}{\ell} \ge2\sqrt{a(v-1)}\ge2\sqrt{60}>15.
    \]
    As \(\ell\le8\) for all five pairs, we have \(k\ge2\ell-1\), and hence \cref{lem:localized} applies.

    \par\smallskip
    (2) \emph{Prime divisors of \(x\).} We claim that every prime divisor of \(x\) is at most \(s+1\).

    Suppose, to the contrary, that \(p>s+1\) is a prime divisor of \(x\). Since \(x\mid(s+1)!F_1\) and \(p\nmid(s+1)!\), we have \(p\mid F_1\). Since \(p>r+1>(v+\ell)/k\), \cref{lem:localized} gives \(\nu_p(F_1)=1\) and \(p^e\mid v+r'\) for some \(1\le r'\le\ell\) with \(p^e>k\). If \(r'=r\), then \((r+1)p^e\mid x\) because \(p>r+1\). This forces \(x\ge(r+1)p^e>v+\ell\), a contradiction. Furthermore, if \(r'\le s\) or \(r'=\ell\), then \(p\) divides two distinct factors \(v+r\) and \(v+r'\) of the product in \cref{eq:index-one-data}, contradicting \(\nu_p(F_1)=1\). Consequently, \(s<r'<\ell\). Since \(p\mid v+r\) and \(p\mid v+r'\), we obtain
    \[
        p\mid r'-r,\ s+1<p\le r'-r\le\ell-1-r.
    \]
    For \(s=2,3,4\), the upper bounds on \(r'-r\) are \(6,4,5\), respectively. The only possibility is \(s=2\) and \(p=5\), yet \(x=v+1\equiv2\pmod5\). This proves the claim.

    \par\smallskip
    (3) \emph{Valuations of the prime divisors.} Since \(x\mid(s+1)!F_1\), \cref{lem:localized} gives
    \[
        \nu_p(x) \le\nu_p((s+1)!)+\nu_p(F_1) \le\nu_p((s+1)!)+1+ \left\lfloor\log_p\frac{v+\ell}{k}\right\rfloor
    \]
    for every prime \(p\mid x\).

    For \(s=2\), the only possible prime divisors of \(x\) are \(2\) and \(3\). Since \(x=v+1\equiv2\pmod4\), we have \(\nu_2(x)=1\). Also, \((v+\ell)/k<2\) gives
    \[
        \nu_3(x)\le\nu_3(3!)+1=2.
    \]
    Hence \(x\mid2\cdot3^2=18\). For \(s=3\), we have \((v+\ell)/k<7/3\), so \(\nu_2(x)\le5\) and \(\nu_3(x)\le2\). Thus \(x\mid2^5\cdot3^2=288\). For \(s=4\), \(x\) is odd since \(x\equiv3\pmod{168}\). The bound \((v+\ell)/k<8/3\) gives \(\nu_3(x)\le2\) and \(\nu_5(x)\le2\), so \(x\mid3^2\cdot5^2=225\).

    \par\smallskip
    (4) \emph{Final contradiction.} We now compare the divisibilities with the congruences in (1). For \(s=2\), we have \(x\ge22\), contradicting \(x\mid18\).

    For \(s=3\), the conditions \(x\equiv3\pmod{105}\) and \(3<x\le288\) give \(x\in\{108,213\}\), neither of which divides \(288\).

    For \(s=4\), the conditions \(x\equiv3\pmod{168}\) and \(3<x\le225\) give \(x=171\), which does not divide \(225\). This completes the proof.
\end{proof}

\section{An effective finiteness theorem}\label{sec:number-theory}
The preceding section leaves diameter three and all indices \(\iota\ge2\). We now bound both weights in the latter case. This will allow us to use a single spectral test for all remaining indices \(\iota\ge2\). The short-interval and reciprocal-sum method of Gordon~\cite{Gordon} and Etzion, Zhang and Zhong~\cite[Section~6]{EZZ} is one component of the argument; the other uses the integral cap spectrum when a short interval is not available.

\begin{theorem}\label{thm:finite}
    If \(\iota\ge2\), then
    \[
        2\le \iota\le31,\ 1\le s\le14,\ k<4000,\ v<8000.
    \]
    In particular \(n<12000\).
\end{theorem}
Recall from \cref{lem:slope} that \(w>\xi h\), where \(\xi=(\iota+\sqrt{\iota\tau/(s+2)})/(s+1)\). This inequality determines which proof method is available. If \(\xi>1\), then \(h<w<k\), so \(v<2k\). After controlling the interval width \(\ell\), we can use the squarefree case of \cref{lem:localized} and the spacing of prime powers. If \(\xi\le1\), this approach need not apply, but the allowed pairs \((\iota,s)\) are few. We instead normalize the cap polynomial using the trace identity and test its integral defects without an a priori bound on the length. By \cref{prop:sign}, \(\iota\ge32\) implies \(s\le7\), hence \(\xi>1\). We therefore divide the proof into the three disjoint ranges in \cref{tab:ranges}.

\begin{table}[H]
    \centering\small
    \caption{Reductions in the proof of \cref{thm:finite}.}\label{tab:ranges}
    \renewcommand{\arraystretch}{1.12}
    \begin{tabular}{@{}cllll@{}}
        \toprule
        Range & Parameters & Method & Reduction & Reference\\ \midrule
        I & \(2\le \iota\le31,\ \xi\le1\) & Integral roots & \(k<4000,\ v<8000\) & \cref{prop:interval}\\
        II & \(\iota\ge32\) & Power spacing & Nonexistence & \cref{prop:large}\\
        III & \(2\le \iota\le31,\ \xi>1\) & Power spacing & \(k<4000,\ v<8000\) & \cref{prop:medium}\\
        \bottomrule
    \end{tabular}
\end{table}

\subsection{Range I. Integral spectral defects}
\begin{proposition}\label{prop:interval}
    In Range I we have \(k<4000\) and \(v<8000\).
\end{proposition}

If \(k\ge4000\) or \(v\ge8000\), optimality gives a lower bound on \(h\). The trace identity then confines \(K/h\) to an interval for each possible sum of the defects, allowing us to test the roots for all larger weights simultaneously.

\begin{proof}
    Suppose \(k\ge4000\) or \(v\ge8000\). By \cref{prop:sign} and the definition of \(\xi\), Range I consists of
    \[
        \begin{array}{ccccc}
            \toprule
            \iota&2&3&4&5\\ \midrule
            s&3\text{--}14&4\text{--}10&6\text{--}8&7\text{--}8\\
            \bottomrule
        \end{array}
    \]
    Indeed, \(\xi\le1\) requires \(s+1\ge \iota\) and \((s+1-\iota)^2(s+2)\ge \iota\tau\). For \(k\ge4000\), the table gives \(D=2\iota+s\le18\), so \(w=k-D-1>3900\). If \(k<4000\), our assumption gives \(v\ge8000\), hence \(h=v-k>4000\). In either case, \cref{eq:endpoints} gives
    \begin{equation}\label{eq:interval-h}
        h\ge h_{\iota,s}:=3900\min\{1,(s-1)/(\iota+1)\}.
    \end{equation}

    (1) \emph{Fixing the sum of the defects.} Use the notation of \cref{lem:defect-sum} with \(S_1=A_{\rm tr}+\binom \iota2\). The distinct defects satisfy \(a_\alpha\ge\alpha+1\). Thus \(S_1\ge\binom \iota2+2\iota\) and \(S_2\le S_1^2\). Together with \cref{eq:defect-sum}, these give
    \begin{equation}\label{eq:trace-box}
        2\iota\le A_{\rm tr}<\frac{C_{\rm tr}(\iota+1)}{s-1},\ 0\le B_{\rm tr}-(2s+1)S_1-\sigma_{\rm tr}\le S_1^2.
    \end{equation}
    Put \(u=1/h\). By \cref{eq:moment-trace,eq:interval-h},
    \[
        \frac Kh=\frac{A_{\rm tr}+B_{\rm tr}u}{C_{\rm tr}},\ 0<u\le h_{\iota,s}^{-1}.
    \]
    Thus fixing \(A_{\rm tr}\) confines \(K/h\) to a short interval even though \(h\) has no upper bound. We can test all possible defects against the same interval.

    (2) \emph{Testing individual roots.} For a candidate defect \(2\le d\le A_{\rm tr}-\iota+1\), put \(y_d=d(d+z)\) as in \cref{eq:roots}, and \(\widehat\Phi_r(y)=h^{-r}\Phi_r(y)\) for \(0\le r\le \iota\). The upper limit follows by subtracting the minimum sum \(2+\cdots+\iota\) of the other defects from \(S_1\). Divide \cref{eq:cap-recurrence} by \(h^{r+1}\) and substitute \cref{eq:moment-trace} to obtain
    \begin{equation}\label{eq:normalized}
        \widehat\Phi_{-1}(y_d)=0,\ \widehat\Phi_0(y_d)=1,\ \widehat\Phi_{r+1}(y_d)=\widehat D_r\widehat\Phi_r(y_d) -\widehat\mu_{r-1}\widehat\omega_r\widehat\Phi_{r-1}(y_d)\ (0\le r<\iota),
    \end{equation}
    where \(\widehat D_r=(y_d-\mu_r-\omega_r)/h\), \(\widehat\mu_{r-1}=\mu_{r-1}/h\) for \(r\ge1\), and \(\widehat\omega_r=\omega_r/h\). For interval arithmetic, we write
    \begin{align*}
        \widehat D_r&=d-r-\frac{(s+1+2r)A_{\rm tr}}{C_{\rm tr}}
        +\left(d(2s+1+d)+2r^2-\frac{(s+1+2r)B_{\rm tr}}{C_{\rm tr}}\right)u,\\
        \widehat\mu_{r-1}&=(s+r)\left(\frac{A_{\rm tr}}{C_{\rm tr}}+\left(\frac{B_{\rm tr}}{C_{\rm tr}}-r+1\right)u\right),\\
        \widehat\omega_r&=r\left(1+\frac{A_{\rm tr}}{C_{\rm tr}}+\left(\frac{B_{\rm tr}}{C_{\rm tr}}+s+1-r\right)u\right).
    \end{align*}
    For \(r=0\) we use the displayed expression for \(\widehat\mu_{-1}\) only as a convention: its value is immaterial since \(\widehat\omega_0=0\). The initial step is therefore included in the recurrence. By \cref{thm:spectral}(1), each true defect satisfies \(\widehat\Phi_\iota(y_d)=0\). Evaluating the recurrence by rational interval arithmetic retains every such integer \(d\), since the interval at each step contains the exact value. By \cref{alg:interval}, only the following rows retain at least \(\iota\) integers. In both rows all retained integers must be defects.
    \[
        \begin{array}{ccccc}
            \toprule
            \iota&s&A_{\rm tr}& (a_1,\ldots,a_\iota)& C_{\rm tr}K=A_{\rm tr}h+B_{\rm tr}\\\midrule
            2&6&8&(2,7)&16K=8h+172\\
            3&4&21&(2,7,15)&21K=21h+504\\
            \bottomrule
        \end{array}
    \]
    The first equality is impossible modulo \(8\), since \(172\equiv4\pmod8\). In the second row \(w=K-6=h+18\). By \cref{eq:offset}, \(4\mid w\) and \(8\mid w+h\), which require \(h\equiv2\) and \(h\equiv3\pmod4\), respectively.
\end{proof}

\subsection{Reciprocal sums and localized powers}

Range I has now been bounded independently of the arithmetic argument below. In Ranges II and III we compare the size of a divisor of \(F_\iota\), supplied by the spectral product formula, with the possible distribution of its prime factors. The prime powers associated with these factors must all lie in the same short interval.

Whenever \(k\ge2\ell-1\) and \(v+\ell<2k\), \cref{lem:localized} gives squarefreeness of \(F_\iota\), and for each prime \(p\mid F_\iota\) there is an integer \(e_p\ge1\) with \(v<p^{e_p}\le v+\ell\). This exponent is unique, since two distinct powers of \(p\) differ by a factor of at least two and \(v+\ell<2v\). In particular \(e_p\) is the exponent of the power in this interval, whereas \(\nu_p(F_\iota)=1\). We will repeatedly use
\begin{equation}\label{eq:power-logs}
    \log v<e_p\log p\le\log(v+\ell)<\log v+1.
\end{equation}
\paragraph{The reciprocal sum.}
For a positive divisor \(T\) of \(F_\iota\), put \(\rho(T)=\sum_{p\mid T}1/e_p\), where the sum runs over primes. The exponents are defined for the fixed interval \((v,v+\ell]\); we suppress this interval dependence in the notation \(\rho(T)\). Since \(T\) is squarefree and each localized power is close to \(v\), we have
\begin{equation}\label{eq:rho-divisor}
    \rho(T)\log v\le \log T=\sum_{p\mid T}\frac{\log(p^{e_p})}{e_p} \le\rho(T)\log(v+\ell).
\end{equation}
The first inequality is strict when \(T>1\). Equivalently, \(\rho(T)\) lies between \(\log T/\log(v+\ell)\) and \(\log T/\log v\). Thus, when \(\ell/v\) is small, \(\rho(T)\) is close to the normalized logarithmic size \(\log T/\log v\).

A large spectral product therefore requires a large reciprocal sum. On the other hand, exponents with a common divisor force the corresponding powers apart, limiting the sum. For \(H\ge2\), write \(R_{\rm pr}(H)=\sum_{\substack{p\le H\\p\text{ prime}}}1/p\) for the prime reciprocal sum. To account for exponents divisible by \(2\) or \(3\), define
\[
    \Delta(v,\ell)= \frac12\left(\left\lceil\frac{\ell}{4\sqrt v}\right\rceil-1\right) +\frac13\left(\left\lceil\frac{\ell}{6v^{2/3}}\right\rceil-1\right).
\]

\begin{theorem}\label{prop:arithmetic-criterion}
    Suppose \(k\ge2\ell-1\), \(v+\ell<2k\) and \(\ell<3v^{3/4}\). Let \(Q,M\) be positive integers with \(Q\mid MF_\iota\), all prime divisors of \(Q\) being smaller than \(v\). Put \(T=\gcd(Q,F_\iota)\).

    \noindent(1) The reciprocal sum satisfies
    \[
        \rho(T)\ge \frac{\log Q-\log M}{\log(v+\ell)}.
    \]

    \noindent(2) Let \(\mathcal E\) be a finite set of primes containing \(2\). If \(H\ge2\) and \(e_p\le H\) for every prime \(p\mid T\) with \(p\notin\mathcal E\), then
    \begin{equation}\label{eq:criterion}
        \rho(T)\le R_{\rm pr}(H)+\frac{\sum_{p\in\mathcal E}\log p}{\log v} +\Delta(v,\ell).
    \end{equation}
    One may replace \(\Delta(v,\ell)\) by \(\ell/(8\sqrt v)+\ell/(18v^{2/3})\). If the exponents outside \(\mathcal E\) are pairwise coprime, one may instead take it to be zero.

    \noindent(3) For any prime \(p_0\mid F_\iota\), one may take \(\mathcal E=\{2,p_0\}\) in (2) and set
    \[
        H=11520\max\{1,\log p_0\}.
    \]
    Under the additional hypothesis \(\ell\le9\sqrt v\), the factor 11520 may be replaced by 5080.
\end{theorem}

In particular, once the hypotheses of \cref{prop:arithmetic-criterion} have been verified, the chosen parameters are impossible if
\[
    \frac{\log Q-\log M}{\log(v+\ell)} >R_{\rm pr}(H)+\frac{\sum_{p\in\mathcal E}\log p}{\log v} +\Delta(v,\ell).
\]
We use this criterion in Ranges II and III. The spectral factors in \(Q\) give the lower bound, while the spacing of localized powers gives the upper bound. We may choose \(H\) using \cref{eq:power-logs} or a reference prime as in \cref{prop:arithmetic-criterion}(3).

\paragraph{Upper bounds.}
For \(H\ge286\), Rosser and Schoenfeld \cite[Theorem~5, (3.18)]{RosserSchoenfeld} give an upper bound of \(\log\log H+B+1/(2\log^2 H)\), where \(B=0.261497212\ldots\). Since \(B+1/(2\log^2 286)<0.28\), this yields
\begin{equation}\label{eq:rs}
    R_{\rm pr}(H)<\log\log H+0.28.
\end{equation}

\begin{lemma}\label{lem:power-spacing}
    Suppose the localized powers \(p^{e_p}\) lie in \((v,v+\ell]\).

    \noindent(1) If distinct odd primes \(p,p'\) have \(d\ge2\) dividing both \(e_p,e_{p'}\), then
    \[
        |p^{e_p}-(p')^{e_{p'}}|>2dv^{1-1/d}.
    \]
    In particular, when \(\ell\le4\sqrt v\) the exponents at odd bases are pairwise coprime.

    \noindent(2) Let \(T\mid F_\iota\), \(H\ge2\), and let \(\mathcal E\) be a set of exceptional prime bases. For each prime \(r\le H\), choose a nonnegative weight \(\gamma_r\) and an upper bound \(m_r\) on the number of \(p\mid T\) outside \(\mathcal E\) for which \(r\mid e_p\). If
    \begin{equation}\label{eq:weight-cover}
        \frac1{e_p}\le\sum_{\substack{r\mid e_p\\r\le H,\ r\text{ prime}}}\gamma_r\ (p\mid T,\ p\notin\mathcal E),
    \end{equation}
    then
    \begin{equation}\label{eq:weighted-upper}
        \rho(T)\le\sum_{\substack{p\mid T\\p\in\mathcal E}}\frac1{e_p} +\sum_{\substack{r\le H\\r\text{ prime}}}m_r\gamma_r.
    \end{equation}
    If all nonexceptional bases are odd, one may take \(m_r=\lceil\ell/(2rv^{1-1/r})\rceil\). If their exponents are pairwise coprime, one may take \(m_r=1\).

\end{lemma}
\begin{proof}
    (1) The \(d\)th roots of the two powers are distinct odd integers greater than \(v^{1/d}\), so they differ by at least two. The mean value theorem gives
    \[
        |p^{e_p}-(p')^{e_{p'}}|>2dv^{1-1/d}\ge4\sqrt v.
    \]
    This is impossible if \(\ell\le4\sqrt v\).

    (2) Sum \cref{eq:weight-cover} over the nonexceptional primes dividing \(T\). Each \(\gamma_r\) occurs at most \(m_r\) times, so adding the exceptional terms gives \cref{eq:weighted-upper}. For odd bases, (1) separates consecutive powers with \(r\mid e_p\) by more than \(2rv^{1-1/r}\). Hence at most \(\lceil\ell/(2rv^{1-1/r})\rceil\) such powers lie in \((v,v+\ell]\). If the exponents are pairwise coprime, each prime \(r\) divides at most one of them.
\end{proof}

Part (2) is useful when the exponents obey further arithmetic restrictions. Several small weights can together cover one reciprocal. An exponent greater than \(H\) need not be exceptional if it satisfies \cref{eq:weight-cover}.

\begin{lemma}\label{lem:power-laurent}
    Suppose that \(\ell\le3v^{3/4}\), \(v+\ell<2v\), and
    \[
        p^{e_p},p_0^{e_{p_0}}\in(v,v+\ell],
    \]
    where \(p,p_0\) are distinct prime divisors of \(F_\iota\) and \(p\) is odd. Then
    \[
        e_p<11520\max\{1,\log p_0\}.
    \]
    If, in addition, \(\ell\le9\sqrt v\), then
    \[
        e_p<5080\max\{1,\log p_0\}.
    \]
\end{lemma}

\begin{proof}
    If \(\log v<800\), then \(e_p<801/\log3<730\) by \cref{eq:power-logs} and \(p\ge3\), so both estimates hold. Assume henceforth that \(\log v\ge800\). Put \(\Lambda=e_{p_0}\log p_0-e_p\log p\ne0\). Both powers belong to \((v,v+\ell]\), so \(|\Lambda|<\log(1+\ell/v)<\ell/v\). Consequently \(\log|\Lambda|<\log\ell-\log v\). Using \(\log3<1.6\), \(\log9<2.4\), and \(\log v\ge800\),
    \[
        \log|\Lambda|<-\eta\log v,~
        \eta=\begin{cases}0.248,&\ell\le3v^{3/4},\\
            0.497,&\ell\le9\sqrt v\text{ in the sharper estimate}.
        \end{cases}
    \]
    Put \(u=\max\{1,\log p_0\}\) and \(x=\log v/(u\log p)\). Laurent's bound \cite[Corollary~2 and Table~1]{Laurent} (see also \cite[Proposition~6.2]{EZZ}), with \(C_2(10)=25.2\), applies since the primes are multiplicatively independent rational integers and the logarithmic height bounds are \(u,\log p\). It gives
    \[
        \log|\Lambda|\ge-25.2u\log p \max\left\{\log\left(\frac{e_{p_0}}{\log p} +\frac{e_p}{u}\right)+0.38,10\right\}^2.
    \]
    By \cref{eq:power-logs}, \(\log v\ge800\) and \(u/\log p_0\le1/\log2\),
    \[
        \frac{e_{p_0}}{\log p}+\frac{e_p}{u} <\frac{801}{800}\left(\frac1{\log2}+1\right)x<2.45x.
    \]
    Consequently,
    \begin{equation}\label{eq:laurent-reduced}
        x<\frac{25.2}{\eta}\max\{\log(2.45x)+0.38,10\}^2.
    \end{equation}
    For \(x\ge5071\), both \(100/x\) and \((\log(2.45x)+0.38)^2/x\) decrease strictly. At \(x=11500\) and \(5071\) the respective right sides of \cref{eq:laurent-reduced} are less than \(11474\) and \(5070.5\) (see \cref{app:three}). Thus \(x<11500\) in general and \(x<5071\) when \(\ell\le9\sqrt v\). Finally \(e_p<(\log v+1)/\log p\le(801/800)xu\), proving the two asserted bounds.
\end{proof}

\begin{proof}[Proof of \cref{prop:arithmetic-criterion}]
    By \cref{lem:localized}, \(F_\iota\) is squarefree and its prime divisors have localized powers. All exponents at primes dividing \(T\) are at least two, since these primes divide \(Q\) and are less than \(v\).

    (1) For \(T=\gcd(Q,F_\iota)\), the divisibility \(Q\mid MF_\iota\) gives \(Q/T\mid M(F_\iota/T)\). As \(Q/T\) and \(F_\iota/T\) are coprime, \(Q/T\mid M\). Hence \(T\ge Q/M\). The upper estimate for \(\log T\) in \cref{eq:rho-divisor} gives the claimed lower bound for \(\rho(T)\).

    (2) Apply \cref{lem:power-spacing}(2) with the ordinary weights \(\gamma_r=1/r\). The least prime factor suffices because \(2\le e_p\le H\) at nonexceptional bases. By \cref{eq:power-logs}, the contribution of the exceptional bases is at most \(\sum_{p\in\mathcal E}\log p/\log v\). For \(r\ge5\) the separation exceeds \(10v^{4/5}>\ell\), so the multiplicity is at most one. The multiplicities at \(r=2,3\) give precisely the correction \(\Delta(v,\ell)\) in \cref{eq:criterion}. In particular,
    \begin{equation}\label{eq:shared-upper}
        \rho(T)\le R_{\rm pr}(H)+\frac{\sum_{p\in\mathcal E}\log p}{\log v} +\frac{\ell}{8\sqrt v}+\frac{\ell}{18v^{2/3}}.
    \end{equation}
    When the nonexceptional exponents are pairwise coprime, all multiplicities are at most one and the correction can be omitted.

    (3) This follows from \cref{eq:power-logs,lem:power-laurent}.
\end{proof}

\subsection{Bounding the localization exponents}
To apply \cref{prop:arithmetic-criterion}, we need \(H\) to depend only on \(\iota\) and not on the unknown length. It suffices to obtain a very coarse length bound when \(s\ge2\), because \cref{eq:power-logs} then controls each exponent logarithmically. This is the sole purpose of the next lemma; its length bound is not the domain of the final finite search. For \(s=1\) we instead obtain a small reference prime from the local designs and apply \cref{lem:power-laurent}.

\begin{lemma}\label{lem:height}
    If \(\iota\ge2\) and \(2\le s\le7\), then \(\log_2 n<32\iota^2\).
\end{lemma}
\begin{proof}
    Use \(A_{\rm tr},B_{\rm tr}\) from \cref{lem:defect-sum}. By the bidiagonal factorization in \cref{lem:jacobi}(3), \(\det\mathsf J=(\det\mathsf L)^2=\prod_{r=0}^{\iota-1}\mu_r\). Using its eigenvalues in \cref{eq:roots} and substituting the trace identity \cref{eq:moment-trace} shows that \(h\) is a root of the integer polynomial
    \[
        P(x)=\prod_{r=0}^{\iota-1}(s+r+1)(A_{\rm tr}x+B_{\rm tr}-C_{\rm tr}r) -C_{\rm tr}^\iota\prod_{\alpha=1}^\iota a_\alpha(x+2s+1+a_\alpha).
    \]
    We show that \(P\) cannot vanish identically. Since \(A_{\rm tr}>0\), equality of the two products would identify the ordered roots \((C_{\rm tr}r-B_{\rm tr})/A_{\rm tr}\), \(0\le r<\iota\), with the ordered roots \(-2s-1-a_\alpha\) in reverse order. Hence
    \[
        a_\alpha=a_1+(\alpha-1)d,\ d=C_{\rm tr}/A_{\rm tr}\in\mathbb Z_{>0},\ B_{\rm tr}=A_{\rm tr}(2s+1+a_\iota).
    \]
    Substituting the progression into \(A_{\rm tr}=S_1-\binom \iota2\) and using \(dA_{\rm tr}=C_{\rm tr}\) gives
    \[
        da_1+\frac{d(d-1)(\iota-1)}2=\iota+s.
    \]
    On the other hand, the formula for \(B_{\rm tr}\) implies \(\sum_\alpha a_\alpha(a_\iota-a_\alpha) =\binom \iota2(2s+1+a_\iota)+\sigma_{\rm tr}\). Summing the progression on the left and dividing by \(\binom \iota2\) gives
    \[
        da_1+\frac{d^2(\iota-2)}3=2s+1+a_\iota+\frac{2(2\iota-1)}3.
    \]
    The left side is at most \(\iota+s+(\iota-1)/3\), since \(d^2/3-d(d-1)/2=d(3-d)/6\le1/3\). Indeed, the difference between the left side and \(\iota+s\) is \(d(3-d)(\iota-1)/6-d^2/3\). The right side exceeds \(\iota+s+(\iota-1)/3\), since \(a_\iota\ge \iota+1\) and \(s\ge2\). Thus \(P\ne0\).

    Write \(\|P\|_1\) for the sum of the absolute values of its coefficients. By \cref{eq:defect-sum}, \(S_1<13\iota^3\), \(C_{\rm tr}\le8\iota^2\), and \(B_{\rm tr}\le15S_1+S_1^2+\sigma_{\rm tr}<220\iota^6\). Each linear factor, including its scalar multiplier \(s+r+1\) or \(C_{\rm tr}a_\alpha\), has norm at most \(2048\iota^8\). Indeed these norms are bounded by \((\iota+7)(A_{\rm tr}+B_{\rm tr}+C_{\rm tr}\iota)\) and \(C_{\rm tr}S_1(16+S_1)\), respectively. Consequently \(\|P\|_1\le2(2048\iota^8)^\iota\). The leading coefficient of \(P\) is a nonzero integer. For \(|x|>1+\|P\|_1\), the absolute value of the leading term exceeds the sum of the absolute values of the other terms. Thus \(h\le1+\|P\|_1\le3(2048\iota^8)^\iota\). Since \(A_{\rm tr}<13\iota^3\), \(B_{\rm tr}<220\iota^6\), \(C_{\rm tr}\ge \iota^2\), and \(s\le7\), we obtain
    \[
        n=2(A_{\rm tr}h+B_{\rm tr})/C_{\rm tr}+2s+2+h <(26\iota+1)h+440\iota^4+16<1024\iota^6(2048\iota^8)^\iota.
    \]
    Taking binary logarithms and using \(\log_2 \iota\le \iota\) gives \(\log_2 n<10+17\iota+8\iota^2<32\iota^2\) for \(\iota\ge2\).
\end{proof}

\begin{lemma}\label{lem:small-prime}
    For \(\iota\ge2\) and \(s=1\), some prime \(p_0\le \iota+3\) divides \(F_\iota\).
\end{lemma}
\begin{proof}
    Here \(\tau=\iota+2,\ m=k-1\). First suppose \(\tau\) has a prime power divisor \(P_0=p^b\ge4\). Using \(v=\iota+\tau L_v\), the integrality of \(L_v\) in \cref{cor:local-arithmetic}(1), and the second divisibility of \cref{eq:short-design-divisibility} at \(r=1\), we obtain
    \[
        v+1\equiv-1\pmod{P_0},\ \binom \tau2\mid\binom{k-\iota}2,\ P_0\mid(m+3)(m+2).
    \]
    The last assertion follows by reducing \(k-\iota=m+3-\tau\) modulo \(P_0\). The two consecutive factors are coprime, so \(u=m\bmod P_0\) is \(P_0-3\) or \(P_0-2\).

    Group the terms in \cref{eq:family-size} into consecutive blocks of length \(P_0\), starting at \(\nu=0\). Since \(\iota=\tau-2\), only the last term of the final block is missing. By Lucas's theorem~\cite{Fine}, the term with \(\nu\equiv-1\pmod{P_0}\) vanishes modulo \(p\) in every full block, since \(u<P_0-1\). For the remaining terms the digits above the lowest \(b\) base-\(p\) digits contribute a common factor within each block. By Vandermonde's identity and Lucas's theorem, the sum of the low-digit factors is
    \[
        \sum_{r=0}^u\binom ur\binom{P_0-1}{r+1} =\binom{P_0-1+u}{u+1}\equiv0\pmod p,
    \]
    since \(0\le u-1<u+1<P_0\). Thus \(p\mid F_\iota\).

    The only remaining \(\tau\ge4\) with no prime power divisor at least \(4\) is \(6\), so \(\iota=4\). By \cref{cor:local-arithmetic}(4), \(7\mid2L_v\) and \(v=4+6L_v\equiv4\pmod7\). The second divisibility of \cref{eq:short-design-divisibility} at \(r=2\) gives \(\binom73\mid\binom{k-3}3\), hence \(7\mid(m-2)(m-3)(m-4)\) and \(m\bmod7\in\{2,3,4\}\). By Vandermonde's identity, \(F_4\equiv\sum_{\nu=0}^4\binom m\nu\binom5{4-\nu} =\binom{m+5}4\equiv0\pmod7\).
\end{proof}

Consequently, under the hypotheses of \cref{prop:arithmetic-criterion} with \(\iota\ge2,\ 1\le s\le7\), we may take
\begin{equation}\label{eq:H}
    \begin{aligned}
        H&=\begin{cases}
            64\iota^2&\iota\ge32,\\
            65536&2\le \iota\le31,
        \end{cases}
        &\mathcal E&=\begin{cases}
            \{2,p_0\}&s=1,\\
            \{2\}&s\ge2.
        \end{cases}
    \end{aligned}
\end{equation}
Indeed, for \(s\ge2\), \(p^{e_p}\le v+\ell<2k\le n\) by \cref{eq:power-logs}, so \(e_p\le\log_2 n<32\iota^2\) by \cref{lem:height}. For \(s=1\), \cref{lem:power-laurent,lem:small-prime} give \(e_p<11520\log(\iota+3)\) for odd \(p\ne p_0\). This is below \(65536\) for \(\iota\le31\) and below \(64\iota^2\) for \(\iota\ge32\), by the endpoint comparisons at \(31,32\) and the decrease of \(\log(\iota+3)/\iota^2\) for \(\iota\ge32\) (see \cref{app:three}).

\subsection{Range II. Excluding large indices}
\begin{proposition}\label{prop:large}
    The range \(\iota\ge32\) is impossible.
\end{proposition}

For large \(\iota\), take \(Q=\prod_\alpha j_\alpha\) in the exclusion criterion of \cref{prop:arithmetic-criterion}. Its size alone is sufficient: after dividing the lower and upper bounds for \(\rho(T)\) by \(\sqrt\iota\), their monotonicity reduces the comparison to \(\iota=32\).

\begin{proof}
    By \cref{prop:sign}, \(s\le7\), so \(\tau=\iota+s+1\le \iota+8\le5\iota/4\). By \cref{eq:double,eq:fisher}, \(k>2\iota\tau\) and \(v/k<\tau/\iota\le5/4\). In particular, both \(2\sqrt{\tau k}\) and \(\sqrt{(\iota+s)k}+\sqrt{\iota v}\) exceed \(s(s+1)\le56\). The two bounds in \cref{eq:width-general}, together with \(k\le v\) and \(\iota\ge32\), yield
    \[
        \frac\ell k\le\frac1k+2\sqrt{\frac \tau k}<0.3,\ \frac{\ell}{\sqrt{\iota v}}\le\frac1{\sqrt{\iota v}}+\sqrt{1+s/\iota}+1<2.2.
    \]
    Thus \(k\ge2\ell-1\) and \(v+\ell<(5/4+0.3)k<2k\). Moreover \(v\ge k>2\iota\tau>2\iota^2\), so \(\ell<2.2\sqrt{\iota v}<3v^{3/4}\). The interval hypotheses of \cref{prop:arithmetic-criterion} are satisfied.

    Take \(Q=\prod_\alpha j_\alpha,\ M=C_{\iota,s}\) and \(T=\gcd(Q,F_\iota)\). By \cref{thm:spectral}(1),(3), \(j_\alpha\ge j_\iota=k-\ell+1>0.7k\) and \(j_\alpha\le m-2<k\le v\). By \cref{eq:basic-size,prop:arithmetic-criterion},
    \[
        \frac{\rho(T)}{\sqrt \iota}> \frac{\sqrt \iota\log(2.8k/\tau^2)}{\log(2k)} \ge\frac{\sqrt \iota\log(4.48)}{\log(5\iota^2)}.
    \]
    Indeed the middle expression increases with \(k\), and at \(k=2\iota\tau\) we have \(5.6\iota/\tau\ge4.48\) and \(4\iota\tau\le5\iota^2\).

    Conversely, \cref{eq:H,lem:small-prime} give \(\sum_{p\in\mathcal E}\log p\le\log(2(\iota+3))<\log v\), since \(v>2\iota^2\). The same bound gives \(v^{1/6}>3\) for \(\iota\ge32\). Using \cref{eq:rs,eq:shared-upper,eq:H} and \(\ell/\sqrt{\iota v}<2.2\), we get
    \[
        \frac{\rho(T)}{\sqrt \iota}< \frac{\log\log(64\iota^2)+1.28}{\sqrt \iota} +2.2\left(\frac18+\frac1{54}\right).
    \]
    The lower bound increases since \(\log(5\iota^2)>4\). The upper bound decreases since \(4/\log(64\iota^2)<\log\log(64\iota^2)+1.28\). Already at \(\iota=32\) the lower bound exceeds \(0.993\) and the upper bound is below \(0.968\), as certified in \cref{app:three}.
\end{proof}

\subsection{Range III. Bounding the weight}
\begin{proposition}\label{prop:medium}
    In Range III we have \(k<4000\) and \(v<8000\).
\end{proposition}

For small indices the product of the \(j_\alpha\) alone can be too small for the exclusion criterion. We therefore enlarge \(Q\) by including even factors from the rest of the product in \cref{eq:prod}. Although these factors can exceed \(v\), they are less than \(2v\), and their prime divisors are consequently less than \(v\). This strengthens the lower bound from \cref{prop:arithmetic-criterion}(1) without changing the form of its upper bound. For diameter five (\(\iota=2,\ s=1\)), we need one extra even factor because \(v+1\) is odd. The following parity argument supplies it.
\begin{lemma}\label{lem:five-even}
    If \((\iota,s)=(2,1)\), then \((1)\) \(v\equiv2\pmod{20}\), \((2)\) \(h>0\), \((3)\) \(k\equiv h\equiv3\pmod4\), and exactly one of the two spectral defects is even.
\end{lemma}

\begin{proof}
    (1) By \cref{lem:local-designs} and \cref{lem:local-design-index-one}(1), the local systems are \(S(4,6,k)\), \(S(3,6,v)\), and \(S(2,5,v+3)\). Applying \cref{eq:design-local-count} gives \(3\mid k\), \(12\mid(k-2)(k-3)\), \(4\mid v-2\), \(20\mid(v-1)(v-2)\) and \(20\mid(v+3)(v+2)\). The last two yield \(v\equiv2\pmod5\), hence \(v\equiv2\pmod{20}\).

    (2) By \cref{lem:defect-sum}(1) and the factorization in \cref{lem:jacobi}(3), \(\Tr(\mathsf J)=6K+h-2\) and \(\det\mathsf J=\mu_0\mu_1=6K(K-1)\). Therefore the two eigenvalues satisfy
    \begin{equation}\label{eq:five-pair}
        y_{a_1}+y_{a_2}=6K+h-2,\ y_{a_1}y_{a_2}=6K(K-1).
    \end{equation}
    If \(h=0\), the integer \(X=(y_{a_2}-y_{a_1})/2\) satisfies
    \[
        X^2=\frac{(6K-2)^2-24K(K-1)}4=3K^2+1.
    \]
    Here \(X\) is an integer because the sum in \cref{eq:five-pair} is even. Also \(k=v\equiv2\pmod{20}\) by (1) and \(3\mid k\), so \(K=k-2\) satisfies \(5\mid K\), \(3\nmid K\). The fundamental solution of \(X^2-3K^2=1\) is \((2,1)\). Hence \(X+K\sqrt3=(2+\sqrt3)^r\) for some \(r\ge1\) \cite[p.~182]{Lenstra}. Modulo 5, \((2+\sqrt3)^3\equiv1\) and the coefficients of \(\sqrt3\) in powers one and two are 1 and 4. Thus \(3\mid r\). As \((2+\sqrt3)^3=26+15\sqrt3\), this implies \(3\mid K\), a contradiction.

    (3) Since \(h>0\), \cref{lem:local-design-index-one}(2) applies at \(s=1\). The system \(S(2,4,k+1)\) gives \(12\mid k(k+1)\), while (1) gives \(12\mid(k-2)(k-3)\). Combining these divisibility conditions modulo \(4\) gives \(k\equiv3\pmod4\); as \(v\equiv2\pmod4\), also \(h\equiv3\pmod4\). Since \(y_d=d(h+d+3)\equiv d\pmod2\), the first identity of \cref{eq:five-pair} gives \(a_1+a_2\equiv1\pmod2\).
\end{proof}

\begin{proof}[Proof of \cref{prop:medium}]
    Suppose \(k\ge4000\). By \cref{prop:sign} and the Range I table in the proof of \cref{prop:interval}, every allowed pair with \(2\le \iota\le31,\ s\ge8\) lies in Range I. Hence \(s\le7\) and \(\tau=\iota+s+1\le39\) in Range III. By \(w>\xi h\) from \cref{lem:slope}, \(w<k\) and \(v=k+h\), we have \(v/k<1+1/\xi\). Using the first bound in \cref{eq:width-general} (whose hypothesis holds since \(k\ge4000\)), we obtain
    \[
        \frac vk<1+\frac1\xi<1.95,\ \frac{\ell}{k}\le\frac1{4000}+2\sqrt{\frac{39}{4000}}<\frac15.
    \]
    The bound \(1+1/\xi<1.95\) is certified for the 198 allowed pairs in \cref{app:three}. If \(v+\ell\ge2k\), then \(\ell=s+a+1\) gives \(a\ge k-h-s-1\). By \cref{eq:roots},
    \[
        y_a\ge(k-h-s-1)(k+s)>4\tau k,
    \]
    since \(k-h>k/20\ge200>4\tau+s+1\). This contradicts \cref{eq:jacobi-bound}. Thus \(v+\ell<2k\) and \(k\ge2\ell-1\).

    By \cref{eq:width-general} and \(v\ge k\ge4000\),
    \[
        \frac{\ell}{\sqrt v}\le\sqrt{\iota+s}+\sqrt\iota +\frac1{\sqrt{4000}}<12.
    \]
    Since \(12<\min\{3v^{1/4},6v^{1/6}\}\), we have \(\ell<3v^{3/4}\) and \(\ell<6v^{2/3}\). For the three groups of pairs in \cref{tab:medium}, the certified upper bounds on \(\ell/\sqrt v\) are \(4,8,12\), respectively. The \(r=3\) correction in \cref{prop:arithmetic-criterion}(2) vanishes, and the \(r=2\) correction is at most \(\delta=0,1/2,1\), respectively, as recorded in the table.

    Put \(M=\iota!(\iota+s)!\) and take
    \[
        Q=\prod_{\alpha=1}^\iota j_\alpha \prod_{\substack{1\le r\le s\\2\mid v+r}}(v+r).
    \]
    For \((\iota,s)=(2,1)\), include in \(Q\) the additional factor \(n+1-j_\alpha=v+2+a_\alpha\) corresponding to the unique even defect in \cref{lem:five-even}. By \cref{eq:prod}, \(Q\mid MF_\iota\). The spectral indices \(j_\alpha\le m-2<k\le v\) by \cref{thm:spectral}(1); the additional even factors are at most \(v+\ell<2k\le2v\), so all their prime divisors are below \(v\). At least \(\lfloor s/2\rfloor\) of \(v+1,\ldots,v+s\) are even. Thus \(Q\) contains at least \(b_{\rm even}\) additional factors exceeding \(k\), where \(b_{\rm even}=\lfloor s/2\rfloor\) except that \(b_{\rm even}=1\) for \((\iota,s)=(2,1)\). Since \(j_\alpha\ge k-\ell+1>4k/5\), the lower bound in \cref{prop:arithmetic-criterion}(1), using \(v+\ell<2k\), gives
    \[
        \rho(\gcd(Q,F_\iota))> f_{\iota,s}(\log k),\ f_{\iota,s}(x)=\frac{(\iota+b_{\rm even})x+\iota\log(4/5)-\log M}{x+\log2},\ x=\log k.
    \]

    The function \(f_{\iota,s}\) increases with \(x\), because its derivative has numerator \((\iota+b_{\rm even})\log2-\iota\log(4/5)+\log M>0\) and denominator \((x+\log2)^2\). The certified lower bounds at \(x=\log4000\) and at \(x=99\) are collected in \cref{tab:medium}. They are obtained by testing each of the 198 pairs in Range III as described in \cref{app:three}.

    If \(\log v<100\), \cref{eq:power-logs} gives \(e_p<101/\log3\) at every odd prime. Taking \(H=286\) and \(\mathcal E=\{2\}\) in \cref{eq:criterion} yields
    \[
        \rho(\gcd(Q,F_\iota))<\log\log286+0.28+\frac{\log2}{\log4000}+\delta <2.10+\delta.
    \]
    Otherwise \(\log v\ge100\) and \(v<2k\) give \(\log k>100-\log2>99\). By \cref{eq:H,lem:small-prime}, \(\sum_{p\in\mathcal E}\log p\le\log(2(\iota+3))\le\log68\). Applying \cref{eq:criterion,eq:rs,eq:H} gives
    \[
        \rho(\gcd(Q,F_\iota))<\log\log65536+0.28+\frac{\log68}{100}+\delta <2.73+\delta.
    \]
    Both bounds contradict \cref{tab:medium}. Thus \(k<4000\), and \(v<2k<8000\).
\end{proof}

\begin{proof}[Proof of \cref{thm:finite}]
    \Cref{prop:large} excludes Range II. In Ranges I and III, \cref{prop:medium,prop:interval} give the bounds on \(k\) and \(v\). The bound \(s\le14\) follows from \cref{prop:sign}. Now \(n=k+v<12000\).
\end{proof}

\section{Completion of the classification}\label{sec:remaining-cases}
We have reduced all indices \(\iota\ge2\) to the finite domain \(2\le \iota\le31\), \(1\le s\le14\), \(k<4000\), \(v<8000\), subject to the sharper bounds on \(s\) in \cref{prop:sign}. A single exact spectral test leaves one candidate, which fails the squarefreeness condition. At index one, only diameter three remains, and a separate argument will restrict the distance between localized prime powers.

\subsection{A single spectral test for all indices at least two}
\begin{theorem}\label{thm:finite-exclusion}
    No diameter-perfect code has \(\iota\ge2\) and \(s\ge1\).
\end{theorem}
\begin{proof}
    By \cref{prop:sign,thm:finite} there are 222 possible pairs \((\iota,s)\) before the weights are chosen. For each pair, the local replication numbers determine \(k\) and \(v\). Impose the bounds of \cref{prop:local-design-size,thm:finite}, the replication and divisibility conditions in \cref{cor:local-arithmetic,eq:adjacent}, and \cref{eq:last-sign}. By \cref{thm:spectral}, the cap polynomial must vanish at \(\iota\) distinct points \(y_d=d(d+z)\) with \(2\le d\le K\). Applying \cref{alg:finite} to these conditions gives exactly one possibility,
    \[
        (\iota,s,k,v)=(2,1,147,222),\ (a_1,a_2)=(2,9).
    \]
    Here \(m=k-s=146\), so \(\ell=s+a_2+1=11\) and \(j_1=m-a_1=144,\ j_2=m-a_2=137\). Since \(v+\ell=233<2k=294\) and \(k=147\ge2\ell-1=21\), \cref{lem:localized} makes \(F_2\) squarefree. But \cref{eq:prod} gives
    \[
        \nu_2(F_2)=\nu_2\left(\frac{223\cdot144\cdot137\cdot226\cdot233}{12}\right) =4+1-2=3,
    \]
    a contradiction.
\end{proof}

\Needspace{9\baselineskip}
\subsection{Diameter three}
\begin{theorem}\label{thm:three}
    No diameter-perfect code has \((\iota,s)=(1,1)\).
\end{theorem}
Here the product of interest has only two large factors. The reciprocal sum is close to two, but the upper estimates used for \(\iota\ge2\) are insufficient. We use the sum differently. First, a refinement of its upper bound forces the existence of a localized power with exponent \(3\), \(5\) or \(9\). Second, the discreteness of a partial reciprocal sum gives a finite bound on the exponent of the reference power \(3^{e_3}\). Finally, the existence of a small-exponent power close to \(3^{e_3}\) translates into a finite test of distances to integers.

For \((\iota,s)=(1,1)\), write \(j=j_1\), \(a=a_1\), \(\ell=a+2\) and \(T_1=j(v+1)/2\). The local designs and the degree-one spectral identity give the starting restrictions.

\begin{lemma}\label{lem:three-local}
    Suppose \((\iota,s)=(1,1)\).

    \noindent(1) We have \(v\equiv1\pmod{12}\), \(k\equiv2\pmod6\), \(h\equiv5\pmod6\), and \(F_1\) is odd with \(3\mid F_1\).

    \noindent(2) We have \(a\equiv0,4\pmod6\), \(v\ge37\), \(h\ge5\), \(a\ge4\), and \(\ell<\sqrt{2v}\). Moreover, \(F_1=T_1(v+\ell)\) is squarefree and its localization exponents are pairwise coprime.

    \noindent(3) Every localization exponent at a prime dividing \(T_1\) is at least two, and
    \begin{equation}\label{eq:last-rho}
        \rho(T_1)>\frac{2\log v-\log3}{\log(v+\ell)}.
    \end{equation}
\end{lemma}

\begin{proof}
    (1) By \cref{lem:local-designs} and \cref{lem:local-design-index-one}(1), the systems \(S(3,4,k)\), \(S(2,4,v)\), \(S(2,4,v+3)\) exist. By \cref{eq:design-local-count}, the first gives \(2\mid k-2\) and \(3\mid(k-1)(k-2)\), so \(k\equiv2,4\pmod6\). The other two require both \(v\) and \(v+3\) to be congruent to \(1\) or \(4\) modulo \(12\), forcing \(v\equiv1\pmod{12}\). Since \(v\ge k\) and the two have opposite parity, \(h>0\). Thus \cref{lem:local-design-index-one}(2) supplies \(S(2,3,k+1)\), giving \(6\mid k(k+1)\). Hence \(k\equiv2\pmod6\), \(h\equiv5\pmod6\). By \cref{eq:family-size} at \(\iota=s=1\), \(F_1=(v+1)((k-1)v+2)/2\). The factors \((v+1)/2\) and \((k-1)v+2\) are odd, and the latter is divisible by \(3\) by the congruences above.

    (2) By \cref{eq:index-one-data} and \(y_a=2(k-2)\) from \cref{lem:jacobi}(2), we have
    \[
        (a+2)j=av+2,\ F_1=T_1(v+\ell),\ 2k=ah+a^2+3a+4.
    \]
    Since \(2k\) is even and \(h\) is odd, the last identity gives \(a\equiv0\pmod2\). Reduction of the first identity modulo 3, with \(j=k-1-a\equiv1-a\pmod3\), gives \((a+2)(1-a)\equiv a+2\pmod3\), or \(a(a+2)\equiv0\pmod3\), so \(a\equiv0,4\pmod6\) and \(a\ge4\). Since \(h\ge5\) and \(a\ge4\), \(2v=(a+2)h+a^2+3a+4\ge62\); the congruence \(v\equiv1\pmod{12}\) then gives \(v\ge37\). The localization inequalities follow from
    \[
        \begin{aligned}
            2(k-2\ell+1)&=ah+(a-2)(a+1)\ge0,\\
            2(k-h-\ell)&=(a-2)h+a^2+a>0,
            &\ 2v-\ell^2=(a+2)h-a>0 .
        \end{aligned}
    \]
    In order, these inequalities give \(k\ge2\ell-1\), \(v+\ell<2k\), and \(\ell<\sqrt{2v}<4\sqrt v\). The squarefreeness and coprimality claims follow from \cref{lem:localized,lem:power-spacing}.

    (3) All prime divisors of \(T_1=j(v+1)/2\) are less than \(v\), since \(j<k\le v\) and \((v+1)/2<v\). Thus \(e_p\ge2\) for \(p\mid T_1\) by \cref{eq:power-logs}. Also \(j=(av+2)/(a+2)>2v/3\) since \(a\ge4\). Therefore \(T_1>v^2/3\), and \cref{eq:last-rho} follows from \cref{eq:rho-divisor}.
\end{proof}

\begin{proof}[Proof of \cref{thm:three}]
    (1) \emph{Forcing a small exponent.} Put \(x=\log v\). By \cref{lem:three-local}(2), \(\log(v+\ell)<x+\log(1+\sqrt{2/v})<x+0.21\) since \(v\ge37\). If \(x\le44\), the odd bases have exponents at most \(40\) by \cref{eq:power-logs}, since \(44.21<41\log3\). By \cref{lem:three-local}(2),(3), the exponents at primes dividing \(T_1\) are pairwise coprime and at least two. Assigning each a distinct prime divisor bounds \(\rho(T_1)\) by \(R_{\rm pr}(40)\). Both \((2x-\log3)/(x+0.21)\) and \((2x-\log3)/(x+0.001)\) increase with \(x>0\). Thus \cref{eq:last-rho} gives (decimal comparisons in \cref{app:three})
    \[
        1.602<\frac{2\log37-\log3}{\log37+0.21} \le\frac{2x-\log3}{x+0.21}<\rho(T_1)\le R_{\rm pr}(40)<1.593.
    \]
    For \(44<x<100\), \(\log(1+\sqrt{2/v})<\sqrt{2/v}<0.001\). Thus \(\log(v+\ell)<x+0.001\), and all exponents at odd bases are at most \(100\) since \(100.001<101\log3\). By the same argument,
    \[
        1.974<\frac{2x-\log3}{x+0.001}<\rho(T_1)\le R_{\rm pr}(100)<1.803.
    \]
    Thus \(x\ge100\). Since \(3\mid F_1\) by \cref{lem:three-local}(1), \cref{eq:power-logs} gives \(e_3>100/\log3>90\). Using \cref{eq:last-rho} and the same monotonicity, we have
    \[
        e_3\ge91,\ \rho(T_1)>\frac{200-\log3}{100+0.001}>1.988.
    \]
    The prime \(3\) serves as a reference whether or not it divides \(T_1\). By \cref{lem:power-laurent} every other exponent is at most \(H=5581>5080\log3\).

    We claim that some \(p\mid T_1\) satisfies \(e_p\in\{3,5,9\}\). These are the pure powers of \(3\) or \(5\) that must be absent before we can replace the ordinary weights \(1/3\) and \(1/5\) by \(1/27\) and \(1/25\), respectively. Suppose that none occurs. Treat the reference base as exceptional only if its exponent has no prime divisor at most \(H\). Its contribution in that case is at most \(1/(H+1)\). Apply \cref{lem:power-spacing}(2) with \(m_r=1\), but replace the ordinary weights at 3 and 5 by
    \[
        \gamma_3=\frac1{27},\ \gamma_5=\frac1{25}.
    \]
    To verify \cref{eq:weight-cover}, let \(e\) be a nonexceptional exponent. If it has a prime divisor \(r\le H\) other than 3 or 5, the ordinary weight \(1/r\) suffices. If both 3 and 5 divide \(e\), their combined weight exceeds \(1/15\ge1/e\). Otherwise the only prime divisor of \(e\) at most \(H\) is 3 or 5. Since \(e\notin\{3,5,9\}\) and \(H>27\), we have \(e\ge27\) or \(e\ge25\), respectively. Hence the new weights cover every nonexceptional exponent, and
    \[
        \rho(T_1)\le R_{\rm pr}(H)-\frac13-\frac15+ \frac1{27}+\frac1{25}+\frac1{H+1} <1.963,
    \]
    where \(R_{\rm pr}(5581)<2.419\) by \cref{app:three}. This contradiction proves the claim, and \(p\ne3\) since \(e_3\ge91\).

    \medskip
    (2) \emph{Discreteness of the reciprocal sum.} Put \(N=v+\ell\) and \(M_H=\lcm(1,\ldots,H)\). Every exponent other than \(e_3\) is at most \(H\), so \(e_3M_H\rho(j)\) is an integer. Since \(1<2v/3<j<k\le v\) by the proof of \cref{lem:three-local}(3), \cref{eq:rho-divisor} gives \(\log j/\log N\le\rho(j)<1\). Thus
    \[
        \frac{\log j}{\log N}\le\rho(j)\le1-\frac1{e_3M_H},\ N\le (N/j)^{e_3M_H}.
    \]
    The identity \(j=(av+2)/\ell\) and \(\ell^2<2v\) give
    \[
        \frac Nj<\left(1+\frac\ell v\right)\frac\ell a =1+\frac2a+\frac{\ell^2}{av}<1+\frac4a.
    \]
    If \(a\ge4M_H\), then \(N/j<1+1/M_H\). Using \((1+1/M_H)^{M_H}<\mathrm e<3\),
    \[
        N\le (N/j)^{e_3M_H}<(1+1/M_H)^{e_3M_H}<3^{e_3}\le N,
    \]
    a contradiction. Hence \(a<4M_H\).

    For the prime \(p\) found in (1), write \(p^{e_p}=v+r\). Since \(F_1=T_1N\) is squarefree, \(p\nmid N\), so \(r\ne\ell\). Both \(p\) and \(v\) are odd, and \(\ell\) is even. Thus \(2\le r\le\ell-2=a\). If \(p\mid(v+1)/2\), then \(p\mid r-1\) and \(p\le a-1\). If \(p\mid j\), then \((a+2)j=av+2\) gives \(p\mid ar-2\), so \(p\le a^2-2\). In either case \(p<a^2\). As \(e_p\le9\),
    \[
        3^{e_3}\le N<2v<2p^9<2a^{18}<2(4M_H)^{18}.
    \]
    The integer comparison in \cref{alg:roots} bounds the last quantity by \(3^{91606}\). Consequently
    \begin{equation}\label{eq:three-exponent-range}
        91\le e_3\le91605.
    \end{equation}

    \medskip
    (3) \emph{Distance from an integer.} The prime found in (1) supplies an integer cube or fifth power localized near \(3^{e_3}\). Since \(e_3\) is now bounded, it remains to test whether this proximity is possible. Choose \(d=5\) if \(e_p=5\), and \(d=3\) otherwise, and put \(b=p^{e_p/d}\). By localization and \(p\ne3\), the distinct powers \(b^d\) and \(3^{e_3}\) belong to \((v,N]\). Since \(\ell<\sqrt{2v}\) by \cref{lem:three-local}(2) and \(v<3^{e_3}\), we have
    \[
        0<|b^d-3^{e_3}|<\ell<2\cdot3^{e_3/2}.
    \]
    In the factorization of \(|b^d-3^{e_3}|\), the factor other than \(|b-3^{e_3/d}|\) is at least \(3^{(d-1)e_3/d}\). Thus
    \begin{equation}\label{eq:three-power-distance}
        0<|b-3^{e_3/d}|<2\cdot3^{e_3/d-e_3/2}<1.
    \end{equation}
    In particular \(d\nmid e_3\), and the necessary condition is
    \[
        \dist(3^{e_3/d},\mathbb Z) <2\cdot3^{e_3/d-e_3/2},
    \]
    where \(\dist(x,\mathbb Z)=\min_{b\in\mathbb Z}|x-b|\). \Cref{alg:roots} excludes this condition for each \(d\in\{3,5\}\) and every exponent \(e_3\) in \cref{eq:three-exponent-range} such that \(d\nmid e_3\). The reduction to representative exponents and the exact integer-root tests are given in \cref{app:three}. This excludes diameter three.
\end{proof}

\subsection{Proof of the main results}\label{sec:concluding}

\begin{proof}[Proof of \cref{thm:interior}]
    Suppose \(\cC\) is diameter-perfect with \(\iota,s>0\). \cref{thm:exclude-index-one,thm:finite-exclusion} leave only \((\iota,s)=(1,1)\), which \cref{thm:three} excludes.
\end{proof}

\begin{proof}[Proof of \cref{thm:main}]
    For a diameter-perfect code, \cref{thm:interior} excludes the intermediate case. The ball case was excluded in \cref{sec:classification}. Thus \(\iota=0\), and \cref{lem:star} gives the required Steiner system. The converse follows from \cite[Lemma~1]{AAK}.
\end{proof}

\begin{proof}[Proof of \cref{cor:bn}]
    Let \(\cC\) be a \(\beta(i)\) design with \(d>0\) and \(1<i<k-d\). By~\cite[Eq.~(1.6)]{BN}, \(n\ge(k-d)(2+d/i)>2k-d\). Complementing the blocks sends \((k,d,i)\) to \((n-k,n-2k+d,k-d-i+1)\)~\cite[Eq.~(1.4)]{BN}, so both hypotheses are preserved. We may therefore assume \(n\ge2k\).

    Put \(t=d+1\) and \(D=k-t\). The minimum Johnson distance is \(D+1\). Averaging \(|\cC\cap\cF_{i-1}(Y)|=1\) over all \((d+2i-1)\)-sets \(Y\) gives \(|\cC|F_{i-1}=\binom nk\). By \cref{eq:code-anticode}, \(\cC\) is diameter-perfect and \(i-1\) is optimal. By \cref{thm:main}, \(\cC\) is an \(S(t,k,n)\), so \(0\) is also optimal. Since \(t\ge2\), \cref{thm:ak-cit} forces \(i=2\) and \(n=(t+1)(k-t+1)\). As \(k\ge t+2\), Hauck's characterization~\cite{Hauck} gives \(S(5,8,24)\). This design is indeed a \(\beta(2)\) design, and its complement is a \(\beta(3)\) design~\cite[Section~6]{BN}.
\end{proof}

Finally, we end this paper with the following remark.

\begin{remark}
For fixed \(k\) and \(1\le D<k\), \cref{thm:main} and Keevash's existence theorem~\cite[Theorem~1.4]{Keevash} imply that, for all sufficiently large \(n\), a diameter-perfect code in \(J(n,k)\) of minimum Johnson distance \(D+1\) exists if and only if
\[
    \binom{k-r}{k-D-r}\ \Bigm|\ \binom{n-r}{k-D-r}\ (0\le r<k-D).
\]
Only this existence criterion requires \(n\) to be sufficiently large.
Etzion~\cite{Etzion} studied several families of diameter-perfect constant-weight codes over larger alphabets.
\begin{question}\label{q:nonbinary}
    Classify the diameter-perfect constant-weight codes in the Hamming metric over alphabets of size at least three.
\end{question}
\end{remark}

\appendix
\crefalias{section}{appendix}
\section{The two spectral tests}\label{app:spectral}
Both algorithms test the cap polynomial from \cref{eq:cap-recurrence}. The first uses interval arithmetic to test an unbounded set of weights in \cref{prop:interval}; the second evaluates the polynomial at explicit integer parameters in \cref{thm:finite-exclusion}. They return parameter tuples satisfying the tested necessary conditions. The accompanying file \texttt{verify.py} implements both algorithms using integer and rational arithmetic; it also certifies the prime reciprocal sums in \cref{app:three}.

\paragraph{Normalized roots (\cref{alg:interval}).}
\emph{Input.} The 24 pairs in Range I together with \cref{eq:interval-h,eq:trace-box,eq:normalized}. For each pair compute \(\tau=\iota+s+1\), \(C_{\rm tr},\sigma_{\rm tr}\) from \cref{lem:defect-sum}, and \(\xi\) from \cref{lem:slope}. Use rational interval arithmetic with constants as point intervals; for sums and differences use extreme endpoint values, and for products take the minimum and maximum of the four endpoint products. Evaluate \(\widehat D_r,\widehat\mu_{r-1},\widehat\omega_r\) in the displayed forms following \cref{eq:normalized}, collecting the coefficient of \(u\) before multiplication. By \cref{eq:interval-h,eq:trace-box}, \(\mathcal I_u\) encloses \(u=1/h\) and \(\mathcal I_B\) encloses \(B_{\rm tr}\). In the algorithm every expression evaluated at intervals denotes its interval enclosure; in particular the zero test is containment in an interval, not evaluation at a selected point. By \cref{eq:moment-trace} and \(w=K-2\iota\), \(W_{\max}=\sup(A_{\rm tr}/C_{\rm tr}+(\mathcal I_B/C_{\rm tr}-2\iota)\mathcal I_u)\) bounds \(w/h\) from above. The test \(W_{\max}\le\xi\) excludes that case by \cref{lem:slope}. Compare the positive quantity \((s+1)W_{\max}-\iota\) with \(\sqrt{\iota\tau/(s+2)}\) by squaring, rejecting also when \((s+1)W_{\max}-\iota\le0\).

\begin{algorithm}[h]
    \caption{Possible defects for large weights in Range I}\label{alg:interval}
    \small
    \begin{algorithmic}[1]
        \Require The 24 pairs in the proof of \cref{prop:interval}.
        \State \(\mathcal S\gets\varnothing\)
        \ForAll{such \((\iota,s)\)}
            \State Compute \(\tau,C_{\rm tr},\sigma_{\rm tr},\xi\) as in the input
            \State \(\mathcal I_u\gets[0,1/h_{\iota,s}]\) using \cref{eq:interval-h}
            \ForAll{integers \(A_{\rm tr}\) in \cref{eq:trace-box}}
                \State \(S_1\gets A_{\rm tr}+\binom \iota2\)
                \State \(\mathcal I_B\gets(2s+1)S_1+\sigma_{\rm tr}+[0,S_1^2]\)
                \State \(W_{\max}\gets\sup(A_{\rm tr}/C_{\rm tr}+(\mathcal I_B/C_{\rm tr}-2\iota)\mathcal I_u)\)
                \If{\(W_{\max}\le\xi\)} \State \textbf{continue} \EndIf
                \State \(\mathcal D\gets\varnothing\)
                \For{\(d=2,\ldots,A_{\rm tr}-\iota+1\)}
                    \State Evaluate \cref{eq:normalized} with \(B_{\rm tr}\in\mathcal I_B,\ u\in\mathcal I_u\) by interval arithmetic
                    \If{\(0\in\widehat\Phi_\iota(y_d)\)} \State \(\mathcal D\gets\mathcal D\cup\{d\}\) \EndIf
                \EndFor
                \If{\(|\mathcal D|\ge \iota\)} \State Insert \((\iota,s,A_{\rm tr},\mathcal D)\) into \(\mathcal S\) \EndIf
            \EndFor
        \EndFor
        \State \Return \(\mathcal S\)
    \end{algorithmic}
\end{algorithm}
\noindent\textbf{Output.} The slope test leaves 43 triples \((\iota,s,A_{\rm tr})\). The 866 evaluations return exactly \((2,6,8,\{2,7\})\) and \((3,4,21,\{2,7,15\})\). The test uses the upper endpoint \(W_{\max}\) because \(w/h>\xi\).

\paragraph{Integer roots (\cref{alg:finite}).}
\emph{Input.} The bounds of \cref{thm:finite,prop:sign} and the local design constraints. For each pair compute \(\tau=\iota+s+1\). The lower bound \(L_{v,\min}=\tau+1\) for \(\iota=2\) and \(L_{v,\min}=2(\tau+1)\) otherwise follows from \cref{prop:local-design-size}. Since \(v=\iota+\tau L_v,\ k=\tau-1+(\iota+1)L_k\), the bounds in \cref{thm:finite,eq:weight-replication,eq:paired} give
\begin{align*}
    L_{v,\min}\le L_v&\le\min\left\{\left\lfloor\frac{7999-\iota}{\tau}\right\rfloor,
    \left\lfloor\frac{3998-\tau}{\iota}\right\rfloor\right\},\\
    2+\left\lfloor\frac{\iota(L_v-1)}{\iota+1}\right\rfloor\le L_k
    &\le\min\left\{1+\left\lfloor\frac{\tau(L_v-1)}{\tau-1}\right\rfloor,
    \left\lfloor\frac{4000-\tau}{\iota+1}\right\rfloor\right\}.
\end{align*}
By \cref{eq:roots,eq:jacobi-bound}, a candidate defect \(d\) satisfies \(d(d+h+2s+1)\le4\tau k\). In the algorithm, \(z=h+2s+1\) as above, and \(d_{\max}\) is the upper bound for \(d\) obtained by solving that quadratic inequality and imposing \(d\le K\) by \cref{thm:spectral}(1). We use the integer square root. Taking the floor of the square root before subtracting \(z\) and dividing by two leaves the final floor unchanged. The lower bound on \(L_k\) encodes the strict replication inequality and ensures \(\beta>0\). Thus every feasible tuple is included, and only necessary conditions are used to reject tuples.\\

\noindent\textbf{Output.} Of the \(20\,796\) tuples reaching the root test, only \((2,1,147,222,\{2,9\})\) survives.

\begin{algorithm}[H]
    \caption{Finite spectral test for all \(\iota\ge2\)}\label{alg:finite}
    \small
    \begin{algorithmic}[1]
        \Require \(2\le \iota\le31\), \(1\le s\) subject to \cref{prop:sign}.
        \State \(\mathcal S\gets\varnothing\)
        \ForAll{allowed \((\iota,s,L_v,L_k)\) in the stated bounds}
            \State \(\tau\gets\iota+s+1\)
            \State \(v\gets \iota+\tau L_v,\ k\gets \tau-1+(\iota+1)L_k,\ h\gets v-k\)
            \State \(K\gets k-s-1,\ w\gets K-2\iota,\ z\gets h+2s+1\)
            \State \(\beta\gets(s+1)w-\iota h\) \Comment{as in \cref{lem:slope}}
            \If{\(h<0\) or \(\tau+1\nmid 2L_v\)} \State \textbf{continue} \EndIf
            \If{any of \cref{eq:adjacent,eq:last-sign,eq:short-design-divisibility} fails}
                \State \textbf{continue}
            \EndIf
            \State \(d_{\max}\gets\min\{K,\lfloor(\sqrt{z^2+16\tau k}-z)/2\rfloor\}\)
            \State \(\mathcal D\gets\{d\in\mathbb Z:\,2\le d\le d_{\max},\ \Phi_\iota(d(d+z))=0\}\) using \cref{eq:cap-recurrence}
            \If{\(|\mathcal D|=\iota\)} \State Insert \((\iota,s,k,v,\mathcal D)\) into \(\mathcal S\) \EndIf
        \EndFor
        \State \Return \(\mathcal S\)
    \end{algorithmic}
\end{algorithm}

\section{Numerical bounds and the integer-distance test}\label{app:three}
\paragraph{Numerical bounds.}
\emph{Input.} The endpoint comparisons in \cref{lem:power-laurent,prop:large,prop:medium,thm:three}. All logarithms without a subscript are natural. Use rational interval arithmetic for the decimal comparisons, as implemented in \texttt{constants.py}. Enclose square roots by consecutive multiples of \(10^{-12}\) using integer square roots. For logarithms first extract powers of two, then use, for \(1\le x\le2,\ u=(x-1)/(x+1)\),
\[
    0\le\log x-2\sum_{j=0}^{19}\frac{u^{2j+1}}{2j+1} \le\frac{2u^{41}}{41(1-u^2)}.
\]
This follows by integrating the geometric series. For nested logarithms apply the bounds separately to both endpoints. Summing \(1/p\) over primes by trial division up to the square root of each candidate gives
\[
    R_{\rm pr}(40)<1.593,\ R_{\rm pr}(100)<1.803,\ R_{\rm pr}(5581)<2.419.
\]
For the numerical bounds in \cref{lem:power-laurent,prop:large}, apply the same interval rules to the displayed expressions at the specified endpoints. For Range III enumerate \(2\le \iota\le31,\ 1\le s\le7\), retaining the 198 pairs with \(\xi>1\). The inequality \(1+1/\xi<1.95\) is equivalent to \(20(s+1)-19\iota<19\sqrt{\iota\tau/(s+2)}\); when the left side is positive, square both sides and compare integers. For each pair compute the upper endpoint of \(\sqrt{\iota+s}+\sqrt\iota+1/\sqrt{4000}\) and the lower endpoints of \(f_{\iota,s}(\log4000)\), \(f_{\iota,s}(99)\) using the interval rules above. The table summarizes the bounds. For each group of pairs, \(\delta\) is the upper bound for \(\Delta(v,\ell)\) in \cref{prop:arithmetic-criterion}(2) for \(k\ge4000\), obtained from the bound on \(\ell/\sqrt v\) in \cref{prop:medium}. The functions \(f_{\iota,s}\) are the lower bounds for the reciprocal sum defined in the same proof.
\begin{table}[H]
    \centering\small
\caption{Upper bounds for \(\Delta\) and strict lower bounds for \(f_{\iota,s}\) in Range III.}
    \label{tab:medium}
    \begin{tabular}{@{}lccc@{}}
        \toprule
        Pairs & \(\delta\)&\(f_{\iota,s}(\log4000)\)&\(f_{\iota,s}(99)\)\\\midrule
        \((2,1),(2,2),(3,1)\)&0&2.141&2.922\\
        \(\iota=3,\ s\ge2\) or \(\iota=4\)&\(1/2\)&2.685&3.881\\
        \(5\le \iota\le31\)&1&3.225&4.840\\\bottomrule
    \end{tabular}
\end{table}

\paragraph{Distance from an integer (\cref{alg:roots}).}
\emph{Input.} The exponent range in \cref{eq:three-exponent-range} and the necessary distance inequality following \cref{eq:three-power-distance}. For \(d=3,5\), cover \([91,91605]\) by consecutive intervals \([E_-,E_+]\) with \(E_+=\min\{\lfloor d(E_--13)/2\rfloor,91605\}\). For each \(e_3\in[E_-,E_+]\) with \(d\nmid e_3\) take the largest \(E\le E_+\) congruent to \(e_3\) modulo \(d\). Then \(E\ge e_3\) and \(E\ge E_+-d+1\). Multiplying \cref{eq:three-power-distance} by the integer \(3^{(E-e_3)/d}\) gives
\[
    \dist(3^{E/d},\mathbb Z) <2\cdot3^{E/d-e_3/2}\le2\cdot3^{-13/2}<0.002 .
\]
The accompanying \texttt{distance.py} checks that each admissible exponent is represented and certifies the floor of the \(d\)th root of \(1000^d3^E\) by comparing consecutive integer powers. For each representative \(E\), put \(r=\lfloor1000\cdot3^{E/d}\rfloor\bmod1000\). The fractional part of \(3^{E/d}\) then lies in \([r/1000,(r+1)/1000)\), so the distance is at least \(\min(r,999-r)/1000\).\\

\noindent\textbf{Output.} The initial inequality \(2(4M_H)^{18}<3^{91606}\) holds. The 38 cube roots and 32 fifth roots give \((b_3,b_5)=(20,9)\). Here \(b_d/1000\) is the certified lower bound for the distance at all representatives of degree \(d\). Both bounds exceed \(0.002\).

\begin{algorithm}[H]
    \caption{Integer distances at representative exponents}\label{alg:roots}
    \small
    \begin{algorithmic}[1]
        \State \(M_H\gets\lcm(1,\ldots,5581)\)
        \If{\(2(4M_H)^{18}\ge3^{91606}\)} \State \Return \textsc{Failure} \EndIf
        \For{\(d\in\{3,5\}\)}
            \State \(E_-\gets91,\ b_d\gets1000\)
            \While{\(E_-\le91605\)}
                \State \(E_+\gets\min\{\lfloor d(E_--13)/2\rfloor,91605\}\)
                \ForAll{\(E\in[\max(E_-,E_+-d+1),E_+]\cap\mathbb Z\) with \(d\nmid E\)}
                    \State \(r\gets\lfloor\sqrt[d]{1000^d3^E}\rfloor\bmod1000\) using integer roots
                    \State \(b_d\gets\min(b_d,r,999-r)\)
                \EndFor
                \State \(E_-\gets E_++1\)
            \EndWhile
        \EndFor
        \State \Return \((b_3,b_5)\)
    \end{algorithmic}
\end{algorithm}
\end{document}